\documentclass[11pt]{article}
\usepackage[letterpaper,margin=1in]{geometry}
\usepackage{amsmath,amssymb,amsthm}
\usepackage{xcolor}
\usepackage[colorlinks=true,citecolor=black,linkcolor=black,urlcolor=blue]{hyperref}

\renewcommand{\ge}{\geqslant}
\renewcommand{\le}{\leqslant}
\theoremstyle{plain}
\newtheorem{theorem}{Theorem}
\newtheorem{lemma}[theorem]{Lemma}
\newtheorem{corollary}[theorem]{Corollary}
\newtheorem{proposition}[theorem]{Proposition}
\theoremstyle{definition}
\newtheorem{definition}[theorem]{Definition}

\theoremstyle{remark}

\usepackage{graphicx}
\usepackage{tikz}
\usepackage{booktabs}
\usepackage[shortlabels]{enumitem}
\hypersetup{pdftitle={The maximum size of a blackout that keeps every lattice rectangle
identifiable}, pdfauthor={Arjun Pemmasani}}
\definecolor{kgray}{HTML}{AAAAAA}
\definecolor{kyellow}{HTML}{FFF64C}
\definecolor{kred}{HTML}{FF6666}
\definecolor{kblue}{HTML}{4A86E8}
\tikzset{
  lab/.style={font=\scriptsize,text=black!55},
  capt/.style={font=\small},
}

\newcommand{\seqnum}[1]{\href{https://oeis.org/#1}{\underline{#1}}}
\newcommand{\ZZ}{\mathbb{Z}}
\newcommand{\strip}{\Sigma_h}
\newcommand{\tmax}{{\tau^*}}
\newcommand{\ubound}{h^2(\log h)^{15}}

\title{The maximum size of a blackout that keeps\\ every lattice rectangle identifiable}

\author{Arjun Pemmasani\\[2pt]
\small Department of Mathematics, Harvey Mudd College, Claremont, California, USA\\
\small\texttt{apemmasani@hmc.edu}}
\date{}

\begin{document}

\maketitle

\begin{abstract}
Suppose we black out some points of an $h\times m$ grid so that every rectangle with corners in the
grid, tilted or not, can be recognized from those of its corners that are not blacked out.
Kagey asked for the largest number $f(h,m)$ of such points. For axis-aligned rectangles
alone the answer is $m+q_h$ with $q_h=\lfloor h^2/4\rfloor$ once $m\ge q_h$, by a theorem
of Neuwirth on bipartite graphs of girth eight. The tilted rectangles also see the order of
the columns, and we ask from which width on they cost nothing. We prove that
$f(h,m)=m+q_h$ for every $h\ge3$ and every $m\ge C\,\ubound$, where $C$ is an absolute
constant. This width is within a power of $\log h$ of the width $q_h$ that is necessary for
$h\ge4$, while an explicit construction needs about $h^4/16$ columns. We place the columns
with 2 black points at random and use the local lemma, and the number of columns that we
need is governed by mean values of the divisor function. In the other direction, a certified computation shows that for $5\le h\le12$ the
tilted rectangles need more than $q_h$ columns.
\end{abstract}


\section{Introduction}\label{sec:intro}

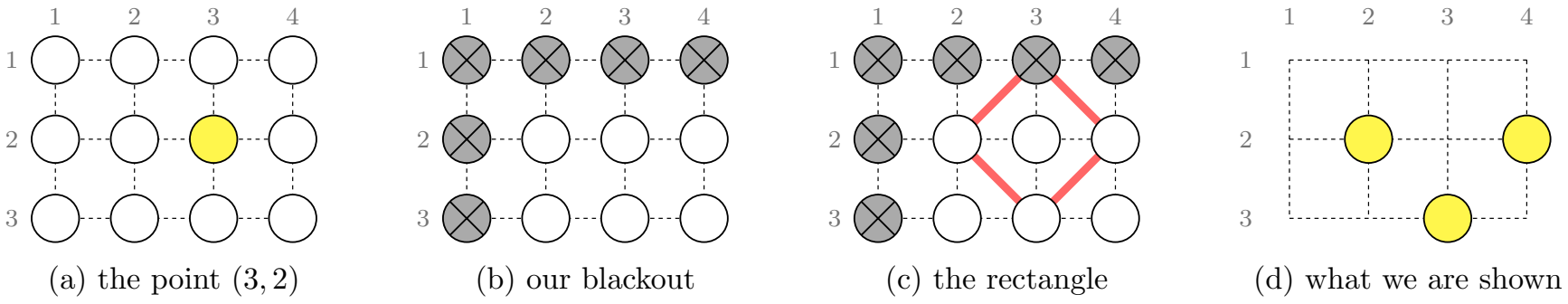
\begin{figure}[ht]
\centering
\resizebox{0.7\textwidth}{!}{%
\begin{tikzpicture}[x=0.9cm,y=0.9cm,baseline=(current bounding box.north)]
  \begin{scope}[xshift=0.000cm]
    \draw[black,line width=0.36pt,dash pattern=on 1.35pt off 1.35pt] (1,-1) -- (4,-1) (1,-2) -- (4,-2) (1,-3) -- (4,-3) (1,-1) -- (1,-3) (2,-1) -- (2,-3) (3,-1) -- (3,-3) (4,-1) -- (4,-3);
    \filldraw[fill=white,draw=black,line width=0.54pt] (1,-1) circle (0.3);
    \filldraw[fill=white,draw=black,line width=0.54pt] (2,-1) circle (0.3);
    \filldraw[fill=white,draw=black,line width=0.54pt] (3,-1) circle (0.3);
    \filldraw[fill=white,draw=black,line width=0.54pt] (4,-1) circle (0.3);
    \filldraw[fill=white,draw=black,line width=0.54pt] (1,-2) circle (0.3);
    \filldraw[fill=white,draw=black,line width=0.54pt] (2,-2) circle (0.3);
    \filldraw[fill=kyellow,draw=black,line width=0.54pt] (3,-2) circle (0.3);
    \filldraw[fill=white,draw=black,line width=0.54pt] (4,-2) circle (0.3);
    \filldraw[fill=white,draw=black,line width=0.54pt] (1,-3) circle (0.3);
    \filldraw[fill=white,draw=black,line width=0.54pt] (2,-3) circle (0.3);
    \filldraw[fill=white,draw=black,line width=0.54pt] (3,-3) circle (0.3);
    \filldraw[fill=white,draw=black,line width=0.54pt] (4,-3) circle (0.3);
    \node[lab] at (1,-0.45) {1};
    \node[lab] at (2,-0.45) {2};
    \node[lab] at (3,-0.45) {3};
    \node[lab] at (4,-0.45) {4};
    \node[lab] at (0.45,-1) {1};
    \node[lab] at (0.45,-2) {2};
    \node[lab] at (0.45,-3) {3};
    \node[capt,anchor=north] at (2.50,-3.45) {(a) the point $(3,2)$};
  \end{scope}
  \begin{scope}[xshift=4.680cm]
    \draw[black,line width=0.36pt,dash pattern=on 1.35pt off 1.35pt] (1,-1) -- (4,-1) (1,-2) -- (4,-2) (1,-3) -- (4,-3) (1,-1) -- (1,-3) (2,-1) -- (2,-3) (3,-1) -- (3,-3) (4,-1) -- (4,-3);
    \filldraw[fill=kgray,draw=black,line width=0.54pt] (1,-1) circle (0.3);
    \draw[black,line width=0.54pt] (0.788,-0.788) -- (1.212,-1.212) (0.788,-1.212) -- (1.212,-0.788);
    \filldraw[fill=kgray,draw=black,line width=0.54pt] (2,-1) circle (0.3);
    \draw[black,line width=0.54pt] (1.788,-0.788) -- (2.212,-1.212) (1.788,-1.212) -- (2.212,-0.788);
    \filldraw[fill=kgray,draw=black,line width=0.54pt] (3,-1) circle (0.3);
    \draw[black,line width=0.54pt] (2.788,-0.788) -- (3.212,-1.212) (2.788,-1.212) -- (3.212,-0.788);
    \filldraw[fill=kgray,draw=black,line width=0.54pt] (4,-1) circle (0.3);
    \draw[black,line width=0.54pt] (3.788,-0.788) -- (4.212,-1.212) (3.788,-1.212) -- (4.212,-0.788);
    \filldraw[fill=kgray,draw=black,line width=0.54pt] (1,-2) circle (0.3);
    \draw[black,line width=0.54pt] (0.788,-1.788) -- (1.212,-2.212) (0.788,-2.212) -- (1.212,-1.788);
    \filldraw[fill=white,draw=black,line width=0.54pt] (2,-2) circle (0.3);
    \filldraw[fill=white,draw=black,line width=0.54pt] (3,-2) circle (0.3);
    \filldraw[fill=white,draw=black,line width=0.54pt] (4,-2) circle (0.3);
    \filldraw[fill=kgray,draw=black,line width=0.54pt] (1,-3) circle (0.3);
    \draw[black,line width=0.54pt] (0.788,-2.788) -- (1.212,-3.212) (0.788,-3.212) -- (1.212,-2.788);
    \filldraw[fill=white,draw=black,line width=0.54pt] (2,-3) circle (0.3);
    \filldraw[fill=white,draw=black,line width=0.54pt] (3,-3) circle (0.3);
    \filldraw[fill=white,draw=black,line width=0.54pt] (4,-3) circle (0.3);
    \node[lab] at (1,-0.45) {1};
    \node[lab] at (2,-0.45) {2};
    \node[lab] at (3,-0.45) {3};
    \node[lab] at (4,-0.45) {4};
    \node[lab] at (0.45,-1) {1};
    \node[lab] at (0.45,-2) {2};
    \node[lab] at (0.45,-3) {3};
    \node[capt,anchor=north] at (2.50,-3.45) {(b) our blackout};
  \end{scope}
  \begin{scope}[xshift=9.360cm]
    \draw[black,line width=0.36pt,dash pattern=on 1.35pt off 1.35pt] (1,-1) -- (4,-1) (1,-2) -- (4,-2) (1,-3) -- (4,-3) (1,-1) -- (1,-3) (2,-1) -- (2,-3) (3,-1) -- (3,-3) (4,-1) -- (4,-3);
    \draw[kred,line width=2.55pt,line join=round] (2,-2) -- (3,-1) -- (4,-2) -- (3,-3) -- cycle;
    \filldraw[fill=kgray,draw=black,line width=0.54pt] (1,-1) circle (0.3);
    \draw[black,line width=0.54pt] (0.788,-0.788) -- (1.212,-1.212) (0.788,-1.212) -- (1.212,-0.788);
    \filldraw[fill=kgray,draw=black,line width=0.54pt] (2,-1) circle (0.3);
    \draw[black,line width=0.54pt] (1.788,-0.788) -- (2.212,-1.212) (1.788,-1.212) -- (2.212,-0.788);
    \filldraw[fill=kgray,draw=black,line width=0.54pt] (3,-1) circle (0.3);
    \draw[black,line width=0.54pt] (2.788,-0.788) -- (3.212,-1.212) (2.788,-1.212) -- (3.212,-0.788);
    \filldraw[fill=kgray,draw=black,line width=0.54pt] (4,-1) circle (0.3);
    \draw[black,line width=0.54pt] (3.788,-0.788) -- (4.212,-1.212) (3.788,-1.212) -- (4.212,-0.788);
    \filldraw[fill=kgray,draw=black,line width=0.54pt] (1,-2) circle (0.3);
    \draw[black,line width=0.54pt] (0.788,-1.788) -- (1.212,-2.212) (0.788,-2.212) -- (1.212,-1.788);
    \filldraw[fill=white,draw=black,line width=0.54pt] (2,-2) circle (0.3);
    \filldraw[fill=white,draw=black,line width=0.54pt] (3,-2) circle (0.3);
    \filldraw[fill=white,draw=black,line width=0.54pt] (4,-2) circle (0.3);
    \filldraw[fill=kgray,draw=black,line width=0.54pt] (1,-3) circle (0.3);
    \draw[black,line width=0.54pt] (0.788,-2.788) -- (1.212,-3.212) (0.788,-3.212) -- (1.212,-2.788);
    \filldraw[fill=white,draw=black,line width=0.54pt] (2,-3) circle (0.3);
    \filldraw[fill=white,draw=black,line width=0.54pt] (3,-3) circle (0.3);
    \filldraw[fill=white,draw=black,line width=0.54pt] (4,-3) circle (0.3);
    \node[lab] at (1,-0.45) {1};
    \node[lab] at (2,-0.45) {2};
    \node[lab] at (3,-0.45) {3};
    \node[lab] at (4,-0.45) {4};
    \node[lab] at (0.45,-1) {1};
    \node[lab] at (0.45,-2) {2};
    \node[lab] at (0.45,-3) {3};
    \node[capt,anchor=north] at (2.50,-3.45) {(c) the rectangle};
  \end{scope}
  \begin{scope}[xshift=14.040cm]
    \draw[black,line width=0.36pt,dash pattern=on 1.35pt off 1.35pt] (1,-1) -- (4,-1) (1,-2) -- (4,-2) (1,-3) -- (4,-3) (1,-1) -- (1,-3) (2,-1) -- (2,-3) (3,-1) -- (3,-3) (4,-1) -- (4,-3);
    \filldraw[fill=kyellow,draw=black,line width=0.54pt] (2,-2) circle (0.3);
    \filldraw[fill=kyellow,draw=black,line width=0.54pt] (4,-2) circle (0.3);
    \filldraw[fill=kyellow,draw=black,line width=0.54pt] (3,-3) circle (0.3);
    \node[lab] at (1,-0.45) {1};
    \node[lab] at (2,-0.45) {2};
    \node[lab] at (3,-0.45) {3};
    \node[lab] at (4,-0.45) {4};
    \node[lab] at (0.45,-1) {1};
    \node[lab] at (0.45,-2) {2};
    \node[lab] at (0.45,-3) {3};
    \node[capt,anchor=north] at (2.50,-3.45) {(d) what we are shown};
  \end{scope}
\end{tikzpicture}%
}
\caption{One round on a valid blackout of the $3\times4$ grid with $6$ points, which is
the largest size. Points are (column, row). Gray crossed circles are black. Panel (c) shows
the red rectangle, and (d) its white corners.}
\label{fig:game}
\end{figure}

Suppose we black out some points of an $h\times m$ grid, and call the remaining points
white. Then someone chooses a rectangle with its corners at grid points, possibly a tilted
one, and tells us which of its corners are white, so a corner at a black point is hidden.
We call this set of white corners the \emph{presentation} of the rectangle. How many points
can we black out if the presentation must always determine the rectangle? We call a
blackout \emph{valid} if every rectangle can be identified from its presentation
(Definition~\ref{def:valid}), and we write $f(h,m)$ for the largest size of a valid
blackout. Figure~\ref{fig:game} shows one round. The problem is due to
Kagey~\cite{kagey001}, and sequence \seqnum{A397315} of the OEIS~\cite{oeis} records the
values of $f(h,m)$.

Two rectangles have the same presentation if and only if no white point is a corner of just
one of them (Lemma~\ref{lem:diff}). Hence a blackout is valid if and only if its white points form a test
cover for the lattice rectangles in the sense of~\cite{deBontridder2003}, where each point
is a test that separates 2 rectangles if it is a corner of just one of them. Then
$hm-f(h,m)$ is the least size of such a cover. Identifying
codes~\cite{KarpovskyChakrabartyLevitin1998} are a related notion for the closed
neighbourhoods of the vertices of a graph. The problem comes from a puzzle, and we know no
application of it. What makes it interesting to us is that it imposes a geometric
condition, which depends on the order of the columns, on an extremal problem for graphs
whose extremal graphs are known, as the next 2 paragraphs explain.

For the axis-aligned rectangles alone the question is an extremal problem for bipartite
graphs. Record a blackout $S$ by its \emph{row-column graph} $G_S$, the bipartite graph
that joins row $j$ to column $i$ when the point in column $i$ and row $j$ is black. For
$m\ge3$, the blackout distinguishes all axis-aligned rectangles if and only if $G_S$ has no
cycle of length $4$ or $6$ (Lemma~\ref{lem:girth}). So this is the very unbalanced case of
the extremal problem for bipartite graphs of girth $8$ with parts of sizes $h$ and
$m$~\cite{decaenszekely1992,decaenszekely1997,Hoory2002,neuwirth2001}, and
Gy\H{o}ri~\cite{gyori1997} bounded the number of edges in the unbalanced case for graphs
without cycles of length $6$. It is a relative of the Zarankiewicz problem~\cite{kst1954,reiman1958}, and F\"uredi and
Simonovits survey both~\cite{FurediSimonovits2013}. Put $q_h=\lfloor h^2/4\rfloor$. By a theorem of
Neuwirth~\cite{neuwirth2001}, such a graph has at most $m+q_h$ edges
(Theorem~\ref{thm:rowbound}), so $f(h,m)\le m+q_h$ for $m\ge3$, and for $m\ge q_h$ the
bound is attained by the following graph. There are $q_h$ columns with 2 black points,
which we call \emph{doubles}, their row pairs are the edges of a complete bipartite graph
on the rows with parts as equal as possible, and every other column is a
\emph{singleton} with 1 black point. For $h\ge4$ nothing else attains the bound
(Proposition~\ref{thm:equality}), so equality needs $m\ge q_h$.

The row-column graph does not see the order of the columns, and the tilted rectangles do.
For example, the 6 columns with the black rows $\{3,4\}$, $\{1,3\}$, $\{1\}$, $\{1\}$,
$\{1,2\}$, $\{2,4\}$, in this order, form a valid blackout of the $4\times6$ grid with $10$
points (Section~S2 of the supplement~\cite{supp}), which is the largest size by the row bound. After we
exchange the first 2 columns, the axis-aligned rectangles are still determined. However,
the tilted rectangle with the corners $(1,3)$, $(2,4)$, $(4,2)$, $(3,1)$ and the
axis-aligned rectangle with the columns $4,5$ and the rows $1,2$ both have the single white
corner $(4,2)$, so the new order is not valid. So the question for all rectangles is from
which width on the doubles and the singletons of the extremal graph can be put in an
order, with a row for each singleton, that also separates the tilted rectangles. For
$h\ge3$ let $m_h$ be the least integer $M\ge1$ such that $f(h,m)=m+q_h$ for every $m\ge M$.
We do not know whether $f(h,m)-m$ is nondecreasing in $m$, which is why the definition asks
for every $m\ge M$. By the above, $m_h\ge q_h$ for every $h\ge4$
(Corollary~\ref{cor:small-m}). We show that $m_h$ is at most $q_h$ times a power of
$\log h$.

\begin{theorem}[the threshold]\label{thm:threshold}
There is an absolute constant $C$ such that $f(h,m)=m+q_h$ for every $h\ge3$ and every
$m\ge C\,\ubound$. Hence $m_h$ exists and $m_h\le C\,\ubound$ for
every $h\ge3$.
\end{theorem}

This is proved in Section~\ref{sec:threshold}. With $m_h\ge q_h$ it determines the
threshold up to a power of $\log h$, and whether $m_h=O(h^2)$ is open.

For some heights the width $q_h$ is not enough, and our second result shows this for
$5\le h\le12$.

\begin{theorem}[the lower bound]\label{thm:lower}
For $5\le h\le12$ we have $m_h\ge q_h+\lfloor(q_h-1)/h\rfloor>q_h$.
\end{theorem}

This rests on a computation with checked certificates, and for general $h$ we only prove
$m_h\ge q_h$. Let $w(h)$ be the largest number of consecutive doubles, with one black row
in each part and distinct row pairs, such that no tilted rectangle inside these columns has
3 or more black corners (Definition~\ref{def:window}). In a valid blackout with $m+q_h$
points every run of consecutive doubles has this property, so the doubles come in runs of
at most $w(h)$ columns separated by singletons, and
$m_h\ge q_h+\lfloor(q_h-1)/w(h)\rfloor$ (Theorem~\ref{thm:window}). We show $w(h)\ge h$, and
checked certificates give $w(h)\le h$ for $4\le h\le12$, which gives
Theorem~\ref{thm:lower}. However,
$w(14)\ge15$, so $w(h)=h$ does not hold for every $h$, and whether $w(h)<q_h$ for every
$h\ge5$ is open (Section~\ref{sec:windows}). For $h\le6$ the value of $f(h,m)$ is
known at every width (Section~S2 of the supplement), and $m_4=6$, $m_5=8$ and $m_6=15$,
while $q_h=4,6,9$. So $m_h>q_h$ can happen, and $m_6$ exceeds the bound of
Theorem~\ref{thm:window}.

Why is Theorem~\ref{thm:threshold} not easy? An explicit construction works for every
$h\ge3$. Let $W_h=1+\lfloor(h-1)^2/4\rfloor$, which bounds the horizontal extent of a
tilted rectangle on $h$ rows. If consecutive doubles are $W_h+1$ columns apart and the
black row of the singletons switches between row $1$ and row $h$ at every double, then no
tilted rectangle reaches 2 doubles and the blackout is valid (Proposition~\ref{thm:general}
in Appendix~\ref{sec:general}). This costs about $h^2/4$ columns for each double, so about
$h^4/16$ in all, and we use it only for $h=3,5,7$. To get down to about $h^2$ columns, many
doubles must lie in the span of one tilted rectangle, so they interact. We use the odd and
the even rows as the 2 parts, let the singletons be black in a few fixed rows, and choose
the columns of the doubles independently at random. Two rectangles with the same white
corners then need 2, 3, or 4 black points in a special position. For fixed rows the number
of such positions is a divisor function of a product of 2 row differences, since 2
perpendicular sides make a product of 2 column differences equal to minus a product of 2
row differences (Lemma~\ref{lem:count}). Let $\tmax(h)$ be the largest number of divisors of an integer
from $1$ to $h^2$. If we bound every count by $\tmax(h)$, the local lemma already gives
$m_h\le C\,h^2\tmax(h)^2$ (Proposition~\ref{prop:uniform}). This is $h^{2+o(1)}$, since
$\tmax(h)=h^{o(1)}$~\cite[Theorem~315]{hardywright2008}.

The square of $\tmax(h)$ comes from the positions that involve only 1 double, which no
choice of its column removes. We remove them by fixing the singletons in up to a constant
times $\tmax(h)$ columns near each double, its gadget, and 2 gadgets must not collide, which
costs $\tmax(h)^2$ for each pair of doubles. However, few integers have nearly $\tmax(h)$
divisors, and on average an integer $k$ has about $\log k$ divisors.
So we charge each double its own divisor count, a weight $u(e)$ that depends on the rows of
its edge $e$. The local lemma needs one bound for each event, so we sort the doubles into
classes of nearly equal weight and give each class its own interval, whose length is
proportional to the square of the weight times the size of the class. The total width is
then governed by the sum of $u(e)^2$ over all doubles. By the Cauchy--Schwarz inequality
this sum is at most a constant times a sum of fourth powers of divisor functions at linear
forms in the rows, which is at most a constant times $h^2(\log h)^{15}$
(Lemma~\ref{lem:moments}). The counts that involve a
second double are averaged over its rows in the same way. Since the mean values of the powers
of $\tau$ are powers of $\log$, we do not expect this method to give $m_h=O(h^2)$.

\paragraph{Related work and organization.} Among problems on configurations in grids, the
nearest to ours are the largest subsets of the $n\times n$ grid that avoid a configuration
of 4 points, which J\'anosik, N\'ador, Nagy and Simon~\cite{JanosikNadorNagySimon2026}
study, and the colorings and dense subsets of a grid without tilted isosceles right
triangles of Shkredov and Solymosi~\cite{shkredovsolymosi2021}. The obstructions of
Section~\ref{sec:threshold} are small configurations of the same kind.

Section~\ref{sec:prelim} gives a criterion for validity, Section~\ref{sec:graph} proves the
row bound and the equality structure, Section~\ref{sec:windows} proves
Theorem~\ref{thm:lower}, and Section~\ref{sec:threshold}, which does not depend on
Section~\ref{sec:windows}, proves Theorem~\ref{thm:threshold}. Appendix~\ref{sec:general}
gives the explicit construction, Appendix~\ref{sec:appendix} the case of odd $h$, and
Appendix~\ref{sec:verify} the computer checks.

\section{Definitions and a criterion for validity}\label{sec:prelim}

When do 2 rectangles look the same? Lemma~\ref{lem:criterion} shows that they leave one of
3 traces in the blackout, a short cycle in the row-column graph, a tilted rectangle with 3
black corners, or a black mixed pair, so we check every construction in this paper against
these 3 traces.

The $h\times m$ grid has $h$ rows and $m$ columns, and its point $(i,j)$ lies in column $i$
and row $j$, with $(1,1)$ at the top left (Figure~\ref{fig:game}). A \emph{rectangle} has
4 grid points as corners and positive area, and we write $C(R)$ for its corner set. We call
$R$ \emph{axis-aligned} if its sides follow the grid lines and \emph{tilted} otherwise. A
\emph{blackout} is a set $S$ of grid points, which we call black, and the other points are
white. The \emph{presentation} of $R$ is its set $C(R)\setminus S$ of white corners, which
is what we are told, so validity is a statement about presentations. Since our blackouts are
built column by column, we record the set $B_i=\{j:(i,j)\in S\}$ of \emph{black rows} of
column $i$, and we call the column \emph{empty}, a \emph{singleton}, or a \emph{double}
when $|B_i|$ is $0$, $1$, or $2$.

\begin{definition}\label{def:valid}
A blackout $S$ is \emph{valid} if distinct rectangles have distinct presentations. We write
$f(h,m)$ for the largest size of a valid blackout of the $h\times m$ grid.
\end{definition}

Transposing the grid gives $f(h,m)=f(m,h)$. A grid with 1 row has no rectangles and the
$2\times2$ grid has 1 rectangle, so $f(1,m)=m$ and $f(2,2)=4$.

\begin{lemma}\label{lem:diff}
Two rectangles $R_1$ and $R_2$ have the same presentation if and only if the set
$C(R_1)\triangle C(R_2)$ is contained in $S$, since a white point in just one of the 2
corner sets is shown for one rectangle and not for the other. Hence every subset of a valid
blackout is valid.
\end{lemma}

Three corners of a rectangle determine it, since the fourth corner is $y+z-x$, where $x$ is
the corner at the right angle and $y,z$ are the other 2. So distinct rectangles have at
most 2 common corners, and if they have the same presentation, then each shows at most 2
corners.

Two rectangles with 2 common corners $p$ and $q$ come in 3 kinds, since $pq$ is a side or
a diagonal of each. The next lemma treats the 2 kinds in which $pq$ plays the same role in
both.

\begin{lemma}\label{lem:compress}
Let the rectangles $R_1\ne R_2$ have exactly 2 common corners $p$ and $q$. If $pq$ is a
side of both or a diagonal of both, then $C(R_1)\triangle C(R_2)$ is the corner set of a
rectangle.
\end{lemma}

\begin{proof}
If $pq$ is a side of both, the other sides are the translates of $pq$ by 2 distinct nonzero
vectors perpendicular to it, so they are opposite sides of a rectangle. If $pq$ is a
diagonal of both, the other diagonals are distinct and have the midpoint and the length of
$pq$, so they are the 2 diagonals of a rectangle.
\end{proof}

\subsection{Tilted rectangles}

We describe a tilted rectangle by its leftmost corner and the 2 sides from it. The bound on
its horizontal extent in Lemma~\ref{lem:span} is the reason why far apart columns do not
interact.

\begin{lemma}\label{lem:leftmost}
A tilted rectangle $R$ has a unique corner $\ell=(x,r)$ in its smallest column. The sides
from $\ell$ are $(a,-b)$ and $(c,d)$ with positive integers $a,b,c,d$ and $ac=bd$, and
the corners are
\begin{equation}\label{eq:tilt-param}
(x,r),\qquad(x+a,\,r-b),\qquad(x+c,\,r+d),\qquad(x+a+c,\,r-b+d).
\end{equation}
The rows of $R$ are $r-b$ to $r+d$. Each of the smallest row, the largest row, and the
largest column of $R$ contains exactly 1 corner.
\end{lemma}

\begin{proof}
No side is vertical, so 2 corners in the smallest column would be opposite and would force
all 4 corners into it. The 2 sides from the unique corner $\ell$ point strictly to the
right and are perpendicular, so one points up and the other down, which
gives~\eqref{eq:tilt-param}, $ac=bd$, and the last statement.
\end{proof}

We call $a+c$ the \emph{span} of $R$, and we put $W_h=1+\lfloor(h-1)^2/4\rfloor$.

\begin{lemma}\label{lem:span}
Every tilted rectangle on $h$ rows has span $a+c\le W_h$.
\end{lemma}

\begin{proof}
The rectangle fits in $h$ rows, so $b+d\le h-1$. Also $(a-1)(c-1)\ge0$. Hence
$a+c\le ac+1=bd+1\le W_h$, where we used that $bd\le\lfloor(b+d)^2/4\rfloor$ for integers.
\end{proof}

\subsection{Mixed pairs}

Lemma~\ref{lem:compress} leaves one way for 2 rectangles to share 2 corners, in which the
segment between the common corners is a side of one rectangle and a diagonal of the other.

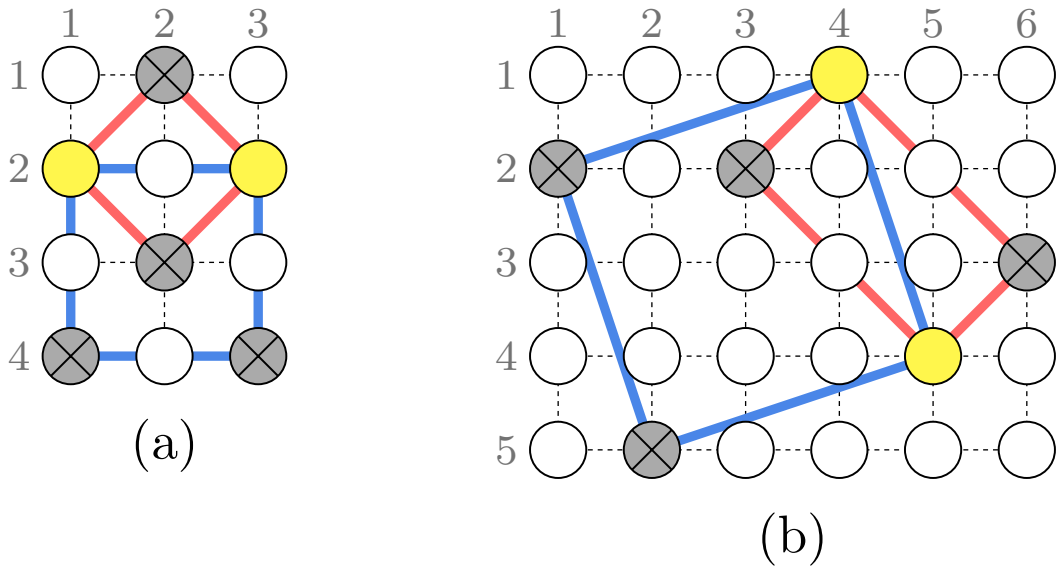
\begin{figure}[ht]
\centering
\begin{tikzpicture}[x=0.62cm,y=0.62cm,baseline=(current bounding box.north)]
  \begin{scope}[xshift=0.000cm]
    \draw[black,line width=0.25pt,dash pattern=on 0.93pt off 0.93pt] (1,-1) -- (3,-1) (1,-2) -- (3,-2) (1,-3) -- (3,-3) (1,-4) -- (3,-4) (1,-1) -- (1,-4) (2,-1) -- (2,-4) (3,-1) -- (3,-4);
    \draw[kblue,line width=1.76pt,line join=round] (1,-2) -- (3,-2) -- (3,-4) -- (1,-4) -- cycle;
    \draw[kred,line width=1.76pt,line join=round] (1,-2) -- (2,-1) -- (3,-2) -- (2,-3) -- cycle;
    \filldraw[fill=white,draw=black,line width=0.37pt] (1,-1) circle (0.3);
    \filldraw[fill=kgray,draw=black,line width=0.37pt] (2,-1) circle (0.3);
    \draw[black,line width=0.37pt] (1.788,-0.788) -- (2.212,-1.212) (1.788,-1.212) -- (2.212,-0.788);
    \filldraw[fill=white,draw=black,line width=0.37pt] (3,-1) circle (0.3);
    \filldraw[fill=kyellow,draw=black,line width=0.37pt] (1,-2) circle (0.3);
    \filldraw[fill=white,draw=black,line width=0.37pt] (2,-2) circle (0.3);
    \filldraw[fill=kyellow,draw=black,line width=0.37pt] (3,-2) circle (0.3);
    \filldraw[fill=white,draw=black,line width=0.37pt] (1,-3) circle (0.3);
    \filldraw[fill=kgray,draw=black,line width=0.37pt] (2,-3) circle (0.3);
    \draw[black,line width=0.37pt] (1.788,-2.788) -- (2.212,-3.212) (1.788,-3.212) -- (2.212,-2.788);
    \filldraw[fill=white,draw=black,line width=0.37pt] (3,-3) circle (0.3);
    \filldraw[fill=kgray,draw=black,line width=0.37pt] (1,-4) circle (0.3);
    \draw[black,line width=0.37pt] (0.788,-3.788) -- (1.212,-4.212) (0.788,-4.212) -- (1.212,-3.788);
    \filldraw[fill=white,draw=black,line width=0.37pt] (2,-4) circle (0.3);
    \filldraw[fill=kgray,draw=black,line width=0.37pt] (3,-4) circle (0.3);
    \draw[black,line width=0.37pt] (2.788,-3.788) -- (3.212,-4.212) (2.788,-4.212) -- (3.212,-3.788);
    \node[lab] at (1,-0.45) {1};
    \node[lab] at (2,-0.45) {2};
    \node[lab] at (3,-0.45) {3};
    \node[lab] at (0.45,-1) {1};
    \node[lab] at (0.45,-2) {2};
    \node[lab] at (0.45,-3) {3};
    \node[lab] at (0.45,-4) {4};
    \node[capt,anchor=north] at (2.00,-4.45) {(a)};
  \end{scope}
  \begin{scope}[xshift=3.224cm]
    \draw[black,line width=0.25pt,dash pattern=on 0.93pt off 0.93pt] (1,-1) -- (6,-1) (1,-2) -- (6,-2) (1,-3) -- (6,-3) (1,-4) -- (6,-4) (1,-5) -- (6,-5) (1,-1) -- (1,-5) (2,-1) -- (2,-5) (3,-1) -- (3,-5) (4,-1) -- (4,-5) (5,-1) -- (5,-5) (6,-1) -- (6,-5);
    \draw[kblue,line width=1.76pt,line join=round] (4,-1) -- (5,-4) -- (2,-5) -- (1,-2) -- cycle;
    \draw[kred,line width=1.76pt,line join=round] (4,-1) -- (6,-3) -- (5,-4) -- (3,-2) -- cycle;
    \filldraw[fill=white,draw=black,line width=0.37pt] (1,-1) circle (0.3);
    \filldraw[fill=white,draw=black,line width=0.37pt] (2,-1) circle (0.3);
    \filldraw[fill=white,draw=black,line width=0.37pt] (3,-1) circle (0.3);
    \filldraw[fill=kyellow,draw=black,line width=0.37pt] (4,-1) circle (0.3);
    \filldraw[fill=white,draw=black,line width=0.37pt] (5,-1) circle (0.3);
    \filldraw[fill=white,draw=black,line width=0.37pt] (6,-1) circle (0.3);
    \filldraw[fill=kgray,draw=black,line width=0.37pt] (1,-2) circle (0.3);
    \draw[black,line width=0.37pt] (0.788,-1.788) -- (1.212,-2.212) (0.788,-2.212) -- (1.212,-1.788);
    \filldraw[fill=white,draw=black,line width=0.37pt] (2,-2) circle (0.3);
    \filldraw[fill=kgray,draw=black,line width=0.37pt] (3,-2) circle (0.3);
    \draw[black,line width=0.37pt] (2.788,-1.788) -- (3.212,-2.212) (2.788,-2.212) -- (3.212,-1.788);
    \filldraw[fill=white,draw=black,line width=0.37pt] (4,-2) circle (0.3);
    \filldraw[fill=white,draw=black,line width=0.37pt] (5,-2) circle (0.3);
    \filldraw[fill=white,draw=black,line width=0.37pt] (6,-2) circle (0.3);
    \filldraw[fill=white,draw=black,line width=0.37pt] (1,-3) circle (0.3);
    \filldraw[fill=white,draw=black,line width=0.37pt] (2,-3) circle (0.3);
    \filldraw[fill=white,draw=black,line width=0.37pt] (3,-3) circle (0.3);
    \filldraw[fill=white,draw=black,line width=0.37pt] (4,-3) circle (0.3);
    \filldraw[fill=white,draw=black,line width=0.37pt] (5,-3) circle (0.3);
    \filldraw[fill=kgray,draw=black,line width=0.37pt] (6,-3) circle (0.3);
    \draw[black,line width=0.37pt] (5.788,-2.788) -- (6.212,-3.212) (5.788,-3.212) -- (6.212,-2.788);
    \filldraw[fill=white,draw=black,line width=0.37pt] (1,-4) circle (0.3);
    \filldraw[fill=white,draw=black,line width=0.37pt] (2,-4) circle (0.3);
    \filldraw[fill=white,draw=black,line width=0.37pt] (3,-4) circle (0.3);
    \filldraw[fill=white,draw=black,line width=0.37pt] (4,-4) circle (0.3);
    \filldraw[fill=kyellow,draw=black,line width=0.37pt] (5,-4) circle (0.3);
    \filldraw[fill=white,draw=black,line width=0.37pt] (6,-4) circle (0.3);
    \filldraw[fill=white,draw=black,line width=0.37pt] (1,-5) circle (0.3);
    \filldraw[fill=kgray,draw=black,line width=0.37pt] (2,-5) circle (0.3);
    \draw[black,line width=0.37pt] (1.788,-4.788) -- (2.212,-5.212) (1.788,-5.212) -- (2.212,-4.788);
    \filldraw[fill=white,draw=black,line width=0.37pt] (3,-5) circle (0.3);
    \filldraw[fill=white,draw=black,line width=0.37pt] (4,-5) circle (0.3);
    \filldraw[fill=white,draw=black,line width=0.37pt] (5,-5) circle (0.3);
    \filldraw[fill=white,draw=black,line width=0.37pt] (6,-5) circle (0.3);
    \node[lab] at (1,-0.45) {1};
    \node[lab] at (2,-0.45) {2};
    \node[lab] at (3,-0.45) {3};
    \node[lab] at (4,-0.45) {4};
    \node[lab] at (5,-0.45) {5};
    \node[lab] at (6,-0.45) {6};
    \node[lab] at (0.45,-1) {1};
    \node[lab] at (0.45,-2) {2};
    \node[lab] at (0.45,-3) {3};
    \node[lab] at (0.45,-4) {4};
    \node[lab] at (0.45,-5) {5};
    \node[capt,anchor=north] at (3.50,-5.45) {(b)};
  \end{scope}
\end{tikzpicture}%

\caption{Two mixed pairs. The common corners $p,q$ are yellow, $R_1$ is blue, and $R_2$ is
red. If the 4 points of the support are black, then both rectangles show exactly $p$
and $q$.}
\label{fig:mixed}
\end{figure}

\begin{definition}\label{def:mixed}
A \emph{mixed pair} is a pair $(R_1,R_2)$ of rectangles with exactly 2 common corners $p$
and $q$ such that $pq$ is a side of $R_1$ and a diagonal of $R_2$. Its \emph{support} is
$C(R_1)\triangle C(R_2)$. The support consists of the side $AB$ of $R_1$ opposite to $pq$
and of the diagonal $CD$ of $R_2$ other than $pq$ (Figure~\ref{fig:mixed}).
\end{definition}

In a mixed pair the rectangles are not both axis-aligned, since a side of an axis-aligned
rectangle is horizontal or vertical and a diagonal is not. We record the equations of a
support.

\begin{lemma}\label{lem:mixedeq}
Let $A,B,C,D$ be the support of a mixed pair as in Definition~\ref{def:mixed}. Then there is
a nonzero integer vector $n$ such that
\[
 n\cdot(B-A)=0,\qquad C+D=A+B+2n,\qquad |D-C|=|B-A|,\qquad D-C\ne\pm(B-A).
\]
\end{lemma}

\begin{proof}
The side $pq$ of $R_1$ is the translate of the opposite side $AB$ by a nonzero integer
vector $n$ perpendicular to $AB$, and we name the common corners so that $p=A+n$ and
$q=B+n$. The diagonals $pq$ and $CD$ of $R_2$ have the same midpoint and the same length,
which gives the next 2 equations. If $D-C=\pm(B-A)=\pm(q-p)$, then $\{C,D\}=\{p,q\}$.
\end{proof}

\subsection{Axis-aligned rectangles and the criterion}

The \emph{row-column graph} $G_S$ of a blackout $S$ is the bipartite graph on the rows
$r_1,\dots,r_h$ and the columns $c_1,\dots,c_m$ that joins $r_j$ to $c_i$ when the point
$(i,j)$ is black. We call $S$ \emph{axis-valid} if distinct axis-aligned rectangles have
distinct presentations. The next lemma turns this into a condition on $G_S$.

\begin{lemma}\label{lem:girth}
If $G_S$ has no cycle of length $4$ or $6$, then $S$ is axis-valid. The converse holds for
$m\ge3$.
\end{lemma}

\begin{proof}
Let $R_1\ne R_2$ be axis-aligned with the same presentation, so that
$C(R_1)\triangle C(R_2)\subseteq S$. They cannot share opposite corners. Hence their common
corners lie in one row or in one column, and by symmetry we can assume that they lie in one
row $a$. With no common corner, $R_1$ is fully black, which gives a cycle of length $4$.
With 2 common corners $(x,a)$ and $(y,a)$, the other rows $b\ne c$ of $R_1$ and $R_2$ give
the cycle $r_b\,c_x\,r_c\,c_y$. With just 1 common corner $(x,a)$, write
$R_1=\{x,y\}\times\{a,b\}$ and $R_2=\{x,z\}\times\{a,c\}$. Then $y\ne z$ and $b\ne c$, and
the 6 black points give the cycle $r_a\,c_y\,r_b\,c_x\,r_c\,c_z$.

Conversely, let $m\ge3$. A cycle $r_j\,c_i\,r_{j'}\,c_{i'}$ gives the rectangles
$\{i,w\}\times\{j,j'\}$ and $\{i',w\}\times\{j,j'\}$ for a third column $w$, and both show
only their white corners in column $w$. A cycle $r_a\,c_x\,r_b\,c_y\,r_c\,c_z$ gives the
rectangles $\{x,y\}\times\{a,b\}$ and $\{y,z\}\times\{a,c\}$, which are black except
possibly at their common corner $(y,a)$.
\end{proof}

The criterion sorts 2 rectangles with the same presentation by their number of common
corners, which is at most 2, as noted above.

\begin{lemma}[criterion]\label{lem:criterion}
Let $S$ be a blackout of the $h\times m$ grid. Suppose that
\begin{enumerate}[(i)]
\item the graph $G_S$ has no cycle of length $4$ or $6$,
\item no tilted rectangle has 3 or more black corners, and
\item no mixed pair has all 4 points of its support black.
\end{enumerate}
Then $S$ is valid.
\end{lemma}

\begin{proof}
Suppose that $R_1\ne R_2$ have the same presentation, so the set
$C(R_1)\triangle C(R_2)$ is black by Lemma~\ref{lem:diff}. By (i) and
Lemma~\ref{lem:girth}, the rectangles are not both axis-aligned. With no common corner,
both rectangles are fully black, and with 1 common corner, both have 3 black corners. One
of them is tilted, so both cases contradict (ii). Suppose finally that they have 2 common
corners $p$ and $q$. If $pq$ is a side of both or a diagonal of both, then
$C(R_1)\triangle C(R_2)$ is the corner set of a fully black rectangle $R_3$ by
Lemma~\ref{lem:compress}. If $R_3$ is tilted, this contradicts (ii), and if $R_3$ is
axis-aligned, its corners give a cycle of length $4$ in $G_S$, which contradicts (i).
Otherwise $(R_1,R_2)$ or $(R_2,R_1)$ is a mixed pair with a black support, which
contradicts (iii).
\end{proof}

Condition (ii) is not necessary. For example, a valid blackout can contain
3 corners of a tilted rectangle, as the blackout of the $4\times6$ grid in the
introduction does.

\section{The row bound and the equality structure}\label{sec:graph}

The bound $m+q_h$ for axis-valid blackouts is due to Neuwirth, and we give a proof since
its cases of equality are what the rest of the paper uses.

\begin{theorem}[row bound, Neuwirth~\cite{neuwirth2001}]\label{thm:rowbound}
Let $m\ge3$. Every axis-valid blackout of the $h\times m$ grid has at most $m+q_h$ points.
Hence $f(h,m)\le m+q_h$.
\end{theorem}

Through Lemma~\ref{lem:girth} this follows from Neuwirth's
Proposition~17~\cite{neuwirth2001}, which for $3\le m<q_h$ gives a smaller bound, and
there he also shows that the bound is attained for $m\ge q_h$.

We contract each column to its black rows. If every column had at most 2 black rows, the
pairs of the doubles would be the edges of a graph on the rows without triangles, and
Mantel's theorem would bound their number by $q_h$. This idea is Neuwirth's
\cite[Section~2.2 and Proposition~3]{neuwirth2001}. He takes all pairs of black rows of a
column, uses the contraction to bound the number of columns with 2 or more black rows, and
gets the bound on the edges from a cubic inequality. For a column with 3 or more black rows
all pairs form triangles, so we join the black rows $B_i$ of each nonempty column by a tree
$T_i$, which has $|B_i|-1$ edges, and we let $H$ be the union of these trees, a graph on the
$h$ rows. This keeps $H$ triangle-free and gives the bound on the edges, with its cases of
equality, at once.

\begin{lemma}\label{lem:H}
Let $m\ge3$ and let $S$ be axis-valid. For any choice of the trees, $H$ is simple and
triangle-free, and $e(H)=|S|-t$, where $t$ is the number of nonempty columns.
\end{lemma}

\begin{proof}
By Lemma~\ref{lem:girth}, $G_S$ has no cycle of length $4$ or $6$. A repeated edge of $H$
would put the same row pair in 2 columns, which gives a cycle of length $4$, so
$e(H)=\sum_i(|B_i|-1)=|S|-t$. Suppose that $H$ contains a triangle $r_ar_br_c$. Its edges
do not all belong to one tree. If 2 columns $i,i'$ supply them, then 2 of $a,b,c$ belong to
$B_i\cap B_{i'}$, which again gives a cycle of length $4$. If 3 columns supply them, we get
the cycle $r_a\,c_i\,r_b\,c_{i'}\,r_c\,c_{i''}$ of length $6$.
\end{proof}

By Mantel's theorem~\cite{mantel1907}, a triangle-free simple graph on $h$ vertices has at
most $q_h$ edges, with equality only for the complete bipartite graph with parts of sizes
$\lfloor h/2\rfloor$ and $\lceil h/2\rceil$.

\begin{proof}[Proof of Theorem~\ref{thm:rowbound}]
Lemma~\ref{lem:H} and Mantel's theorem give $|S|=t+e(H)\le m+q_h$.
\end{proof}

We did not find a description of all the blackouts that attain the bound in the
literature, and it follows from the case of equality in
Mantel's theorem.

\begin{proposition}[equality structure]\label{thm:equality}
Let $h\ge4$ and $m\ge3$. A blackout of the $h\times m$ grid with $m+q_h$ points is
axis-valid if and only if
\begin{enumerate}[(a)]
\item every column is a singleton or a double,
\item the $q_h$ doubles have distinct row pairs, and
\item these pairs are the edges of a complete bipartite graph on the rows with parts of
sizes $\lfloor h/2\rfloor$ and $\lceil h/2\rceil$.
\end{enumerate}
\end{proposition}

So a valid blackout with $m+q_h$ points is determined by 3 choices, which are the 2 parts
of the rows, the order of the columns, and the row of each singleton. The row-column graph
sees only the first choice, and the remaining sections are about the other 2.

\begin{proof}
Let $S$ be axis-valid with $m+q_h$ points. Equality in the proof of the row bound forces
$t=m$ and $e(H)=q_h$, so by the case of equality in Mantel's theorem $H$ is the complete
bipartite graph as in (c), for every choice of the trees. To prove (a) we change a tree in a column with 3 or more black
rows and find a triangle. Suppose that $|B_i|\ge3$. Then $T_i$ has a vertex $v$ with 2
neighbors $u$ and $w$, which lie in one part. Since $h\ge4$, the part of $v$ contains
another vertex $z$. Replace the edge $vw$ of $T_i$ by $uw$, which gives another tree on
$B_i$. Since $H$ is simple, only the edge $vw$ leaves it, so the new graph $H$ contains
$uz$, $wz$, and $uw$, which contradicts Lemma~\ref{lem:H}. This proves (a), so the tree
edges are the row pairs of the doubles, which gives (b) and (c).

Conversely, assume (a) to (c). By (a) and (b), no 2 columns share 2 black rows, so $G_S$
has no cycle of length $4$. A cycle $r_a\,c_x\,r_b\,c_y\,r_c\,c_z$ needs doubles on
$\{a,b\}$, $\{b,c\}$, and $\{a,c\}$, which contradicts (c). Now apply
Lemma~\ref{lem:girth}.
\end{proof}

\begin{corollary}\label{cor:small-m}
Let $h\ge4$ and $3\le m<q_h$. Then $f(h,m)\le m+q_h-1$. Hence $m_h\ge q_h$ for $h\ge4$.
\end{corollary}

\begin{proof}
A valid blackout with $m+q_h$ points would have $q_h$ doubles in different columns by
Proposition~\ref{thm:equality}. This applies to the width $m=q_h-1$, which is at least $3$,
and gives the last statement.
\end{proof}

\section{Windows and the lower bound}\label{sec:windows}

Why should equality need more than $q_h$ columns? By Proposition~\ref{thm:equality}, a valid
blackout with $m+q_h$ points and $m=q_h$ would consist of doubles only. We show that
doubles cannot stand next to each other for long. A run of consecutive doubles contains
no 3 corners of a tilted rectangle of the run, and the longest set of columns with this
property is the quantity $w(h)$ of the lower bound. This section does not depend on
Section~\ref{sec:threshold}.

\begin{definition}\label{def:window}
Let $h\ge4$, and let $(\mathcal A,\mathcal B)$ be a partition of the rows $1,\dots,h$ with
$|\mathcal A|=\lceil h/2\rceil$ and $|\mathcal B|=\lfloor h/2\rfloor$. A \emph{window} of
width $k$ is a set $P$ of $2k$ points of the $h\times k$ grid with the following 3
properties.
\begin{enumerate}[(i)]
\item Every column contains 2 points of $P$, one in a row of $\mathcal A$ and one in a row
of $\mathcal B$.
\item The $k$ row pairs of the columns are distinct.
\item Every tilted rectangle of the $h\times k$ grid has at most 2 corners in $P$.
\end{enumerate}
We write $w(h)$ for the largest width of a window, over all such partitions. By (ii) we have
$w(h)\le q_h$.
\end{definition}

A window is a necessary local condition. It asks nothing of the mixed pairs or of the
columns outside the run.

\begin{theorem}[lower bound]\label{thm:window}
Let $h\ge4$ and $m\ge3$ with $f(h,m)=m+q_h$. Then
\[
 m\ \ge\ q_h+\Bigl\lfloor\frac{q_h-1}{w(h)}\Bigr\rfloor .
\]
Hence $m_h\ge q_h+\lfloor(q_h-1)/w(h)\rfloor$ for every $h\ge4$.
\end{theorem}

We show that every run of doubles in a valid blackout with $m+q_h$ points is a window, so
it has at most $w(h)$ columns, and then we count the singletons between the runs.
Property (iii) has 2 parts. A tilted rectangle with 3 black corners and a white corner in
a double shows the same white corner as an axis-aligned rectangle, since every row pair
across the 2 parts is taken by some double. A tilted rectangle with 4 black corners is
excluded by the next lemma, which holds for every valid blackout.

\begin{lemma}\label{lem:fullyblack}
Let $h\ge4$ and $m\ge4$. In a valid blackout of the $h\times m$ grid, no tilted rectangle has
4 black corners.
\end{lemma}

\begin{proof}
Let $R$ be a tilted rectangle with black corners and diagonals $XZ$ and $YV$. In each case we
give 2 distinct rectangles of the grid whose corner sets have the symmetric difference
$C(R)$, so they have the same presentation by Lemma~\ref{lem:diff}.

Suppose first that a diagonal, say $XZ$, is not parallel to an axis. Let $E$ and $F$ be the
other 2 corners of the axis-aligned rectangle $R_1$ with the opposite corners $X$ and $Z$.
They are grid points. The segments $XZ$, $YV$ and $EF$ have the same midpoint and the same
length, and $\{E,F\}\ne\{Y,V\}$ since $R$ is tilted. So $Y,E,V,F$ are the corners of a
rectangle $R_2$ with the diagonals $YV$ and $EF$, and
$C(R_1)\triangle C(R_2)=\{X,Y,Z,V\}$.

Suppose now that both diagonals are parallel to the axes. Then $R$ is a square with the
corners $o\pm(d,0)$ and $o\pm(0,d)$ for a grid point $o$ and an integer $d\ge1$. Let $d\ge2$.
The points $o+(1-d,1)$ and $o+(1,1-d)$ lie on 2 opposite sides of $R$. The segment between
them is parallel to the side from $o-(d,0)$ to $o-(0,d)$, and it cuts $R$ into 2 rectangles
with the sides $(d,-d)$ and $(1,1)$, and $(d,-d)$ and $(d-1,d-1)$. The symmetric difference
of their corner sets is $C(R)$. Let $d=1$. Since $m\ge4$ and $h\ge4$, there are signs
$s,t\in\{1,-1\}$ such that $o+(2s,t)$ and $o+(s,2t)$ are grid points. Put $u=(s,t)$ and
$v=(s,-t)$, and write the corners of $R$ as $z$, $z+u$, $z+v$, $z+u+v$ with $z=o-(s,0)$.
The translate $R+u$ and the rectangle with the corners $z$, $z+2u$, $z+v$, $z+2u+v$ lie in
the grid, and the symmetric difference of their corner sets is $C(R)$.
\end{proof}

\begin{proof}[Proof of Theorem~\ref{thm:window}]
Let $S$ be a valid blackout with $m+q_h$ points. By Proposition~\ref{thm:equality}, $q_h$ columns
are doubles, the other $m-q_h$ columns are singletons, and the row pairs of the doubles are
the edges of a complete bipartite graph with parts $\mathcal A$ and $\mathcal B$ as in
Definition~\ref{def:window}. Also $m\ge q_h\ge4$ by Corollary~\ref{cor:small-m}.

No tilted rectangle $R$ has 3 black corners and a white corner in a double. Let the white
corner be $(x,\rho)$, and let $(x,\sigma)$ be the black point of column $x$ whose row is in
the other part. Some double $z\ne x$ has the row pair $\{\rho,\sigma\}$. The axis-aligned
rectangle $\{x,z\}\times\{\rho,\sigma\}$ then shows only the corner $(x,\rho)$, as $R$ does,
which contradicts the validity of $S$. With Lemma~\ref{lem:fullyblack}, every tilted
rectangle whose corners lie in doubles has at most 2 black corners.

So every run of consecutive doubles is a window, and it has at most $w(h)$ columns. Hence
there are at least $\lceil q_h/w(h)\rceil$ maximal runs. Consecutive maximal runs are
separated by a singleton, so $m-q_h\ge\lceil q_h/w(h)\rceil-1=\lfloor(q_h-1)/w(h)\rfloor$.
The last statement follows with $m=m_h$, since $m_h\ge q_h\ge4$.
\end{proof}

The bound improves on $m_h\ge q_h$ as soon as $w(h)<q_h$. We know $w(h)$ for 9 heights.

\begin{proposition}\label{prop:wvalues}
For every $h\ge4$ we have $w(h)\ge h$, and $w(h)=h$ for $4\le h\le12$.
\end{proposition}

\begin{proof}
For even $h$ take the $h$ columns with the row pairs
$\{1,2\},\{2,3\},\dots,\{h-1,h\},\{1,h\}$ in this order. For odd $h$ take the row pairs
$\{1,h\},\{1,2\},\{2,3\},\dots,\{h-2,h-1\},\{1,h-1\}$. In both cases (i) and (ii) hold when
the rows $1,2,\dots$ alternate between the 2 parts and, for odd $h$, the row $h$ is in the
part that does not contain row $1$. Let $P$ be the set of the $2h$ black points. Call
$Q=(h,1)$ and, for odd $h$, $T=(1,h)$ \emph{exceptional}, and the other points of $P$
\emph{regular}. The regular points lie on the 2 neighboring lines $y=x$ and $y=x+1$ for
even $h$, and $y=x$ and $y=x-1$ for odd $h$.

We prove (iii). Three corners of a tilted rectangle contain a right angle whose 2 sides
are not parallel to the axes, and we show that $P$ has no such right angle whose fourth
corner lies in the $h\times h$ grid. A vector $u$ between 2 regular points has the form
$(t,t+\epsilon)$ with $\epsilon\in\{0,\pm1\}$, so if it is not parallel to an axis, its 2
coordinates are both positive or both negative. Two such vectors are not perpendicular, so
the right angle contains an exceptional point. The vectors from $Q$ to the other points
have a first coordinate at most $0$ and a second coordinate at least $0$, so 2 of them are
perpendicular only if one of them has a zero coordinate. Hence the vertex of the right
angle is not $Q$, and in the same way it is not $T$. Let the vertex be a regular point
$v=(x,y)$. If the sides end at $T$ and $Q$, their dot product is $(1-x)(h-x)+(h-y)(1-y)$.
Both terms are at most $0$, and both vanish only for $v=(1,1)$, where a side is vertical.
Otherwise the sides are $u$ and $Q-v$ or $T-v$, for a vector $u$ between regular points,
and the fourth corner is $Q+u$ or $T+u$. The coordinates of $u$ have the same sign, so
$Q+u$ has a column larger than $h$ or a row smaller than $1$, and $T+u$ has a column
smaller than $1$ or a row larger than $h$. This proves (iii).

For $4\le h\le12$, the statement that a window of width $h+1$ exists, with the partition
left free, is an unsatisfiable SAT instance with a checked LRAT certificate
(Appendix~\ref{sec:verify}).
\end{proof}

The equality $w(h)=h$ does not hold for every $h$. On 14 rows the 15 columns with the row
pairs
\[
\begin{gathered}
\{1,14\},\{1,4\},\{2,7\},\{3,10\},\{13,14\},\{2,9\},\{5,12\},\{1,8\},\\
\{4,11\},\{7,14\},\{2,3\},\{6,13\},\{9,14\},\{12,14\},\{1,2\},
\end{gathered}
\]
in this order, form a window for the part $\mathcal A=\{1,3,7,9,11,12,13\}$, so
$w(14)\ge15$. Here (i) and (ii) can be read off, and (iii) is a finite check over the 30
points, which the script \texttt{papers/extremal/scripts/check\_window14.py} of the
repository~\cite{repo} carries out.

With Theorem~\ref{thm:window}, Proposition~\ref{prop:wvalues} gives
\[
 m_h\ \ge\ 4,\ 7,\ 10,\ 13,\ 17,\ 22,\ 27,\ 32,\ 38\qquad\text{for }h=4,5,\dots,12,
\]
while $q_h=4,6,9,12,16,20,25,30,36$. So $m_h>q_h$ for $5\le h\le12$, which proves
Theorem~\ref{thm:lower}. Also $m_4=6>q_4$, while $m_5=8$ and $m_6=15$
(Section~S2 of the supplement) show that the bound is not sharp.

\section{The upper bound}\label{sec:threshold}

In this section we prove Theorem~\ref{thm:threshold}. A \emph{parity edge} is a pair
$\{r,s\}$ of rows with $r$ odd and $s$ even. There are $q_h$ parity edges, and they are the
edges of a complete bipartite graph as in Proposition~\ref{thm:equality}(c). Our blackouts have
one double for each parity edge and a singleton in every other column. In a long interval
of columns, which we call a \emph{block}, all singletons are black in one of 2 fixed rows,
the \emph{sea rows} $1$ and $g$ of the block.

We follow the plan given in the introduction. The columns of the doubles are chosen
independently and uniformly at random in intervals, so that many doubles lie in the column
range of one tilted rectangle. Two rectangles with the same presentation then need 2, 3,
or 4 black points in a special position, which we call an obstruction
(Table~\ref{tab:obstructions}), and we sort the obstructions by the number of doubles they
meet. Those that meet no double lie in the 2 sea rows and do not exist
(Lemma~\ref{lem:sea}). Those that meet 1 double cannot be avoided by moving the double, so
we fix the singletons in a few columns near each double as in a pattern that we call its
gadget (Lemma~\ref{lem:onedouble}). Those that meet 2, 3, or 4 doubles are the bad events
of the random choice, and the local lemma finds columns that avoid them all
(Lemma~\ref{lem:local}). This gives the uniform placement (Lemma~\ref{lem:placement}), and
the placement by classes (Lemma~\ref{lem:classes}) brings the bound to a power of $\log h$.
The intervals of different classes are separated by $8W_h$ columns
(Lemma~\ref{lem:separation}). Lemma~\ref{lem:block} and Proposition~\ref{prop:polylog} put
the pieces together. For odd $h$ we use 4 blocks with different sea rows, and the $O(h)$
edges with a small row or with one of a few row sums, which we call not normal, get the
uniform placement (Appendix~\ref{sec:appendix}). Write $\tau(k)$ for the number of divisors of $k$.

\subsection{Obstructions}

We work in the strip $\strip=\ZZ\times\{1,\dots,h\}$, so that we can translate columns
freely. A rectangle \emph{of the strip} has its corners in $\strip$, and the lemmas of
Section~\ref{sec:prelim} hold in the strip with the same proofs. A \emph{blackout of the
strip} is a subset of $\strip$, whose points we call black.

The conditions (ii) and (iii) of Lemma~\ref{lem:criterion} forbid 3 black corners of a
tilted rectangle and a black support of a mixed pair. We split the second case. If the side
$AB$ of the support is vertical, then $A$ and $B$ are the 2 points of a double, and they
are black in any case. What remains is a condition on the other 2 points alone, and we call
them a rival pair.

\begin{definition}\label{def:obstruction}
We use 3 kinds of \emph{obstructions}.
\begin{enumerate}[(1)]
\item A \emph{corner triple} consists of 3 corners of a tilted rectangle of the strip.
\item A \emph{mixed quadruple} is the support $\{A,B,C,D\}$ of a mixed pair of the strip
whose side $AB$ is not vertical.
\item Let $R$ be a tilted rectangle of the strip that has a vertical diagonal $pq$, where
the rows of $p$ and $q$ have different parity. The other 2 corners of $R$ form a
\emph{rival pair}.
\end{enumerate}
A blackout \emph{contains} an obstruction if all points of the obstruction are black.
\end{definition}

\begin{table}[ht]
\centering
\small
\begin{tabular}{@{}llll@{}}
\toprule
obstruction & points & forbidden by & count for fixed rows\\
\midrule
corner triple & 3 corners of a tilted rectangle & (ii) & $2\tmax(h)$\\
mixed quadruple & side $AB$ not vertical, diagonal $CD$ & (iii) & $4\tmax(h)$\\
rival pair & diagonal $CD$, where $AB$ is a double & (iii) & $2\tmax(h)$\\
\bottomrule
\end{tabular}
\caption{The 3 kinds of obstructions, the condition of Lemma~\ref{lem:criterion} they come
from, and the bound of Lemma~\ref{lem:count}.}
\label{tab:obstructions}
\end{table}

\begin{lemma}[reduction]\label{lem:reduction}
Let $S$ be a blackout of the $h\times m$ grid. Suppose that every column is a singleton or a
double, that the doubles have distinct row pairs, and that these pairs are parity edges. If
$S$ contains no obstruction, then $S$ is valid.
\end{lemma}

\begin{proof}
We check the conditions of Lemma~\ref{lem:criterion}. The graph $G_S$ has no cycle of length
$4$ since the doubles have distinct pairs. A cycle of length $6$ would need 3 doubles
whose pairs form a triangle, and the parity edges form a bipartite graph. A tilted
rectangle with 3 black corners gives a corner triple. Let $(R_1,R_2)$ be a mixed pair with
common corners $p,q$ and black support $A,B,C,D$. If the side $AB$ is not vertical, the
support is a mixed quadruple. Suppose that $AB$ is vertical. Then $A$ and $B$ are 2 black
points of one column, so their rows form a parity edge. The side $pq$ of $R_1$ is vertical
with the same 2 rows. Now $pq$ is a diagonal of $R_2$, so $R_2$ is tilted, and $\{C,D\}$ is
a rival pair.
\end{proof}

\begin{lemma}\label{lem:obswidth}
The points of an obstruction lie in $2W_h+1$ consecutive columns.
\end{lemma}

\begin{proof}
For corner triples and rival pairs this holds since a tilted rectangle has span at most
$W_h$ (Lemma~\ref{lem:span}). In a mixed pair $(R_1,R_2)$ with common corners $p,q$, at
least one rectangle is tilted. If both are tilted, they share the corner $p$ and have span
at most $W_h$. If $R_2$ is axis-aligned, its columns are those of $p$ and $q$, which are
columns of $R_1$. If $R_1$ is axis-aligned and $pq$ is not vertical, then $pq$ is
horizontal, and the columns of $R_1$ are again those of $p$ and $q$.
\end{proof}

A rival pair is governed by a Pythagorean equation. The vertical diagonal $pq$ has an odd
integer length $\Lambda$, and the diagonal $CD$ has the same length and the same midpoint, so
the differences of the columns and of the rows of $C$ and $D$ are the legs of a right
triangle with hypotenuse $\Lambda$.

\begin{lemma}[rival pairs]\label{lem:rival}
Let $\{C,D\}$ be a rival pair with $C$ in row $c$, $D$ in row $c'$, and $c\le c'$. Then
$c'-c$ is odd, and there is an integer $j\ge1$ with
\[
 c-j\ge1,\qquad c'+j\le h,\qquad 4j(c'-c+j)=(C_x-D_x)^2 ,
\]
where $C_x$ and $D_x$ are the columns of $C$ and $D$. In particular, no point of a rival
pair lies in row $1$ or in row $h$, and the 2 points lie in rows of different parity.
\end{lemma}

\begin{proof}
Let $R$ and $pq$ be as in Definition~\ref{def:obstruction}(3), and let $\Lambda$ be the
length of $pq$, which is an odd integer. Put $\delta=C_x-D_x$ and $d=c'-c$, so that
$\Lambda^2=\delta^2+d^2$. Here $\delta\ne0$, since $CD$ is not vertical, and so
$\Lambda>d$. The rows of $p$ and $q$ are $\frac12(c+c'-\Lambda)$ and
$\frac12(c+c'+\Lambda)$. They are integers, so $\Lambda-d$ is even. Write $\Lambda=d+2j$
with $j\ge1$. Then $d$ is odd, the rows of $p$ and $q$ are $c-j$ and $c'+j$, and
$\delta^2=\Lambda^2-d^2=4j(d+j)$.
\end{proof}

The next 2 lemmas give blackouts without obstructions. The first one is the reason for
the conditions that the second sea row $g$ is even and $2g-1>h$, so $g=h$ is excluded when
$h$ is odd. If 3 corners of a tilted rectangle lie in 2 rows $y_0$ and $y_1$, then 2 of
them are opposite corners in one row $y_0$, and the fourth corner lies in row $2y_0-y_1$,
which is outside the strip for the rows $1$ and $g$ when $2g-1>h$. For a mixed quadruple
the rows of $A,B$ and of $C,D$ have the same sum modulo $2$, and $1+g$ is odd.

\begin{lemma}[two sea rows]\label{lem:sea}
Let $g$ be an even integer with $2\le g\le h$ and $2g-1>h$. No obstruction has all its
points in the rows $1$ and $g$.
\end{lemma}

\begin{proof}
Suppose that 3 corners of a tilted rectangle $R$ lie in the rows $1$ and $g$. Then 2 of
them lie in one row $y_0$, and they are opposite, since a tilted rectangle has no
horizontal side. So no other corner lies in row
$y_0$, and the third corner lies in the other row $y_1$. The center of $R$ is in row $y_0$,
so the fourth corner is in row $2y_0-y_1$. This row is $2-g<1$ or $2g-1>h$, a
contradiction.

Let $\{A,B,C,D\}$ be a mixed quadruple in the rows $1$ and $g$, and let $n=(n_1,n_2)$ be as
in Lemma~\ref{lem:mixedeq}. Write $B-A=(x,y)$, where $x\ne0$. The equation $C+D=A+B+2n$
shows that the rows of $C$ and $D$ have the same sum modulo $2$ as the rows of $A$ and
$B$. Since $1+g$ is odd, either both pairs lie in one row each, or both pairs meet both
rows. In the first case $y=0$, so $n_1x=0$ gives $n_1=0$, and $D-C$ is horizontal with
$|D-C|=|x|$. Then $D-C=\pm(B-A)$, a contradiction. In the second case the row sums are
equal, so $n_2=0$. Then $n_1x=0$ gives $n=0$, a contradiction.

By Lemma~\ref{lem:rival}, a rival pair has no point in row $1$ and does not lie in one row.
\end{proof}

A \emph{chain} is a set of points of $\ZZ^2$ in which any 2 points $P,P'$ satisfy $P\le P'$
or $P'\le P$ in both coordinates. The gadget of a double will be a chain.

\begin{lemma}[chains]\label{lem:chain}
A chain contains no corner triple and no mixed quadruple.
\end{lemma}

In a chain every difference of 2 points has 2 coordinates of one sign, so 2 such
differences are perpendicular only if one of them is parallel to an axis. For a mixed
quadruple we project on the side $AB$. The points $C$ and $D$ project strictly inside the
segment, the chain then puts them between $A$ and $B$, and $|D-C|=|B-A|$ forces
$D-C=B-A$.

\begin{proof}
Let $Q_0,Q_1,Q_2$ be a corner triple with the right angle at $Q_0$. The vectors $Q_1-Q_0$
and $Q_2-Q_0$ are sides of a tilted rectangle, so all their coordinates are nonzero. In a
chain, each of them has 2 positive or 2 negative coordinates. Then their dot product is not
$0$, a contradiction.

Let $\{A,B,C,D\}$ be a mixed quadruple in a chain, with $n$ as in
Lemma~\ref{lem:mixedeq}. We can name the points so that $A\le B$ and $C\le D$. We measure
the position of a point along the side $AB$ by $\varphi(P)=(P-A)\cdot U$ with $U=B-A$, so
that $\varphi(A)=0$ and $\varphi(B)=|U|^2$. The equations $C+D=A+B+2n$ and $n\cdot U=0$
give $\varphi(C)+\varphi(D)=|U|^2$. Also $|\varphi(D)-\varphi(C)|=|(D-C)\cdot U|<|U|^2$,
since $|D-C|=|U|$ and $D-C\ne\pm U$. Hence $0<\varphi(P)<|U|^2$ for $P\in\{C,D\}$. The
coordinates of $U$ are nonnegative. So a point $P\le A$ has $\varphi(P)\le0$, and a point
$P\ge B$ has $\varphi(P)\ge|U|^2$. Since the 4 points form a chain, we get
$A\le C\le D\le B$. Then $0\le D-C\le B-A$ in both coordinates, and $|D-C|=|B-A|$ forces
$D-C=B-A$, a contradiction.
\end{proof}

Finally we count obstructions with given rows. In each case one column difference is a
divisor of a fixed nonzero integer, and it determines the others up to a bounded number of
choices. For a corner triple, the perpendicular sides $(x_1,y_1-y_0)$ and $(x_2,y_2-y_0)$
give $x_1x_2=-(y_1-y_0)(y_2-y_0)$, so $x_1$ is a divisor of a number that the rows fix.
This is how divisor functions enter the construction. For a real number $x$ put $\tau_0(x)=\tau(|x|)$ if $x$ is a nonzero integer and
$\tau_0(x)=0$ otherwise, and put $\tmax(h)=\max\{\tau(k):1\le k\le h^2\}$.

\begin{lemma}[counting]\label{lem:count}
Fix rows $y_0,y_1,y_2,y_3$.
\begin{enumerate}[(a)]
\item There are at most $2\tau_0(k)$ triples $(Q_0,Q_1,Q_2)$ such that $\{Q_0,Q_1,Q_2\}$ is
a corner triple with the right angle at $Q_0$, the point $Q_i$ lies in row $y_i$, and $Q_0$
lies in column $0$. Here $k=(y_1-y_0)(y_2-y_0)$.
\item Consider the quadruples $(A,B,C,D)$ that form a mixed quadruple with side $AB$ and
diagonal $CD$, with these points in the rows $y_0,y_1,y_2,y_3$ and with $A$ in column $0$.
Put $y=y_1-y_0$, $t=y_3-y_2$, and $n_2=\frac12(y_2+y_3-y_0-y_1)$. If $y\ne0$, there are at
most $4\tau_0(n_2y)$ of them, and none unless $n_2$ is an integer. If $y=0$, there are at
most $4\tau_0(t^2)$ of them.
\item There are at most $2\tau_0(d^2)$ rival pairs $\{C,D\}$ with $C=(0,y_0)$ and $D$ in row
$y_1$, where $d=y_1-y_0$.
\end{enumerate}
The integers $k$, $n_2y$, $t^2$, and $d^2$ have absolute value at most $h^2$, so each of
these numbers is at most $4\tmax(h)$.
\end{lemma}

\begin{proof}
(a) Write $Q_1-Q_0=(x_1,y_1-y_0)$ and $Q_2-Q_0=(x_2,y_2-y_0)$. All 4 coordinates are
nonzero, and $x_1x_2=-k$. So $k\ne0$, $x_1$ is a positive or negative divisor of $k$, and
$x_1$ determines $x_2$.

(b) Let $n=(n_1,n_2)$ be as in Lemma~\ref{lem:mixedeq}, and write $B-A=(x,y)$ and
$D-C=(z,t)$. The second coordinate of $n$ is the number $n_2$ of the statement, and
$|n_2|\le h-1$ since $A+n$ lies in the strip. We have $x\ne0$, $n_1x=-n_2y$, and
$x^2+y^2=z^2+t^2$. Suppose first that $y\ne0$. Then $n_2\ne0$, since otherwise $n=0$. So $x$
is a positive or negative divisor of the nonzero integer $n_2y$. Each such $x$ determines
$n_1$ and allows at most 2 values of $z$. Suppose now that $y=0$. Then $n_1=0$ and
$x^2-z^2=t^2$. Here $t\ne0$, since otherwise $D-C=\pm(B-A)$. Hence $|x|-|z|$ is a positive
divisor of $t^2$, and it determines $|x|$ and $|z|$, where $z=0$ is allowed. This gives at
most $4\tau(t^2)$ pairs $(x,z)$. In both cases $x$, $z$, and $n$ determine $B=A+(x,y)$ and
then $C$ and $D$, by $C+D=A+B+2n$.

(c) By Lemma~\ref{lem:rival}, the column $\delta$ of $D$ satisfies $\delta^2+d^2=\Lambda^2$
with $d\ne0$ and an integer $\Lambda$. Then $\Lambda-|\delta|$ is a positive divisor of
$d^2$, and it determines $|\delta|$.
\end{proof}

\subsection{One double}

Fix an even integer $g$ with $2\le g\le h$ and $2g-1>h$, and let the sea rows be $1$ and
$g$. Consider one double, in column $0$, among singletons in the sea rows. An obstruction
that meets this double and no other can use only a few columns, and we collect them in a
set $A_e$. In these columns we will not leave the row of the singleton free. We let it be
row $1$ to the left of the double and row $g$ to its right. If both rows of the double are
at most $g$, the black points near the double then form a chain, which contains no corner
triple and no mixed quadruple by Lemma~\ref{lem:chain}. We need a fixed pattern here since
these obstructions involve no second double, so no random choice of columns removes them.
A rival pair of a point of the double and a singleton does not depend on such a choice, so
we exclude it by a condition on the edge, which by Lemma~\ref{lem:rival} says that certain
integers are not squares. For $g=h$ every parity edge satisfies the conditions, and for odd
$h$ no single $g$ works for all parity edges, which is why Appendix~\ref{sec:appendix} uses
4 blocks.

\begin{definition}\label{def:good}
A parity edge $e=\{r,s\}$ with $r$ odd is \emph{good for $g$} if $r\le g$, $s\le g$, and
$j(g-r+j)$ is not a perfect square for any integer $j$ with $1\le j\le\min(r-1,h-g)$. Its
\emph{gadget} is the blackout
\[
 \Gamma_e=\{(x,1):x<0\}\cup\{(0,r),(0,s)\}\cup\{(x,g):x>0\}
\]
of the strip. An obstruction is \emph{private to $e$} if it has a point in column $0$, all
its points in column $0$ lie in the rows $r$ and $s$, and all its other points lie in the
rows $1$ and $g$. Let $A_e$ be the set of integers $a\ne0$ such that some corner triple or
mixed quadruple private to $e$ has a point in column $a$.
\end{definition}

\begin{lemma}[one double]\label{lem:onedouble}
Let $e$ be good for $g$.
\begin{enumerate}[(a)]
\item We have $|A_e|\le2^{14}\,\tmax(h)$, and $|a|\le2W_h$ for every $a\in A_e$.
\item The gadget $\Gamma_e$ contains no corner triple and no mixed quadruple.
\item No rival pair consists of a point $(0,c)$ with $c\in e$ and a point in row $1$ or
$g$.
\end{enumerate}
\end{lemma}

\begin{proof}
(a) In a private obstruction every point lies in one of the 4 rows $r,s,1,g$. By
Lemma~\ref{lem:count}(a), there are at most $4^3\cdot2\tmax(h)$ corner triples with rows
in this set, up to horizontal translations. Each of them has at most 3 translates with a
point in column $0$, and each translate has at most 2 other columns. This gives at most
$768\,\tmax(h)$ elements of $A_e$. In the same way, Lemma~\ref{lem:count}(b) gives at most
$4^4\cdot4\tmax(h)\cdot4\cdot3=12288\,\tmax(h)$ elements. The bound on $|a|$ is
Lemma~\ref{lem:obswidth}.

(b) Since $r,s\le g$, the gadget is a chain, so this is Lemma~\ref{lem:chain}.

(c) Let $\{(0,c),D\}$ be such a rival pair. By Lemma~\ref{lem:rival}, $D$ is not in row
$1$. So $D$ is in row $g$, and $c$ is odd, that is $c=r<g$. Lemma~\ref{lem:rival} gives
an integer $j$ with $1\le j\le\min(r-1,h-g)$ such that $4j(g-r+j)$ is a perfect square.
Then $j(g-r+j)$ is a perfect square, which contradicts Definition~\ref{def:good}.
\end{proof}

\subsection{Many doubles}

Let $\mathcal E$ be a set of parity edges that are good for $g$. We give each
$e\in\mathcal E$ a column $X_e$, and we put $A_e^*=A_e\cup\{0\}$. The bad events below are
the ways in which 2, 3, or 4 doubles can interact. In (B1) the fixed columns around 2
doubles collide, in (B2) the doubles hold a rival pair, and in (B3) they hold a corner
triple or a mixed quadruple together with singletons in the sea rows. For a set
$L\subseteq\mathcal E$ with $2\le|L|\le4$, we say that the columns $(X_e)_{e\in L}$ are
\emph{bad} if at least one of the following holds.
\begin{enumerate}[(B1)]
\item $L=\{e,f\}$ and the sets $X_e+A_e^*$ and $X_f+A_f^*$ intersect.
\item $L=\{e,f\}$ and $\{(X_e,c),(X_f,c')\}$ is a rival pair for some $c\in e$ and
$c'\in f$.
\item The columns $X_e$ with $e\in L$ are distinct, and there is a corner triple or a
mixed quadruple $Q$ with the following 2 properties. Every point of $Q$ in a column $X_e$
with $e\in L$ lies in a row of $e$, and every other point of $Q$ lies in row $1$ or $g$.
For every $e\in L$, at least one point of $Q$ lies in column $X_e$.
\end{enumerate}
These conditions only depend on the differences of the columns. Fix an edge $e_0\in L$,
and let $G_L$ be the number of integer vectors $(\delta_e)_{e\in L}$ with $\delta_{e_0}=0$
that are bad as columns. The local lemma needs only a bound on these numbers, since for
independent uniform columns in $\{1,\dots,N\}$ the set $L$ is bad with probability at most
$G_L/N^{|L|-1}$.

\begin{lemma}[local lemma]\label{lem:local}
Let $\mathcal E$ be a set of parity edges that are good for $g$, and let $N\ge1$ be an
integer such that
\[
 \sum_{L\ni e}G_L\,N^{-(|L|-1)}\le\frac1{16}\qquad\text{for every }e\in\mathcal E,
\]
where the sum is over the sets $L\subseteq\mathcal E$ with $2\le|L|\le4$. Then there are
columns $X_e\in\{1,\dots,N\}$ for $e\in\mathcal E$ such that $(X_e)_{e\in L}$ is not bad
for any such $L$.
\end{lemma}

\begin{proof}
Choose the $X_e$ independently and uniformly from $\{1,\dots,N\}$, and let $E_L$ be the
event that $(X_e)_{e\in L}$ is bad, so that $\Pr(E_L)\le p_L=G_LN^{-(|L|-1)}$. The event
$E_L$ is mutually independent of the events $E_{L'}$ with $L'\cap L=\emptyset$. Put
$\theta_L=2p_L<1$. Each $L'$ that meets $L$ contains one of the at most 4 elements of $L$,
so these $L'$ have total weight at most $4\cdot2\cdot\frac1{16}=\frac12$, and
$\theta_L\prod_{L'\cap L\ne\emptyset}(1-\theta_{L'})\ge\theta_L/2=p_L\ge\Pr(E_L)$. So the
local lemma~\cite[Lemma~5.1.1]{alonspencer2016} shows that with positive probability no
event $E_L$ occurs.
\end{proof}

To bound $G_L$ for (B3) we fix the rows of the points, so that Lemma~\ref{lem:count}
bounds the columns, and we record which point of $Q$ lies in which double. If $Q$ is a
corner triple, list its points as $(Q_0,Q_1,Q_2)$ with the right angle at $Q_0$. If $Q$ is
a mixed quadruple, list them as $(A,B,C,D)$ with the side $AB$ and the diagonal $CD$. Give
each point of the list a \emph{type}. A point in a column $X_e$ with $e\in L$ gets the type
$(e,c)$, where $c\in e$ is its row, and we call it a point of $e$. This is well defined
since the columns $X_e$ are distinct. Every other point gets its row, which is $1$ or $g$,
as its type, and we call it a \emph{sea point}. There are at most 10 types, so there are
at most $10^3+10^4$ lists of types. A list of types $T$ fixes the rows of the points. Let
$\gamma_T$ be the number of lists of points $Q^*$ of the same kind that have these rows and
their first point in column $0$, which Lemma~\ref{lem:count}(a) and (b) bounds.

\begin{lemma}[bad vectors]\label{lem:badvectors}
Let $L\subseteq\mathcal E$ with $2\le|L|\le4$. Then $G_L$ is at most the sum of the
following 3 numbers, where the first 2 are present only for $L=\{e,f\}$.
\begin{enumerate}[(G1)]
\item $(|A_e|+1)(|A_f|+1)$, which bounds the vectors that are bad by (B1).
\item $\sum_{c\in e,\,c'\in f}2\tau_0\bigl((c-c')^2\bigr)$, which bounds the vectors that
are bad by (B2).
\item $\sum_T\gamma_T$, where the sum is over the lists of types $T$ in which every
$e\in L$ occurs, which bounds the vectors that are bad by (B3).
\end{enumerate}
\end{lemma}

\begin{proof}
For $|L|=2$ a vector is determined by the difference $X_f-X_e$. In (B1) this difference
lies in $A_e^*-A_f^*$, which has at most $(|A_e|+1)(|A_f|+1)$ elements. In (B2), for each of
the 4 choices of $c\in e$ and $c'\in f$, Lemma~\ref{lem:count}(c) applied to the translate
of the rival pair by $-X_e$ columns allows at most $2\tau_0((c-c')^2)$ differences. In
(B3) let $T$ be the list of types of $Q$, so that every $e\in L$ occurs in $T$. Then $Q$ is
a horizontal translate of some $Q^*$ counted by $\gamma_T$. If it is the translate by $x$
columns, then $X_e$ is $x$ plus the column of every point of $Q^*$ of type $(e,c)$, so
$Q^*$ and $T$ determine all differences $X_e-X_{e_0}$.
\end{proof}

With the last sentence of Lemma~\ref{lem:count} this gives the uniform bound.

\begin{lemma}[uniform placement]\label{lem:placement}
There is an absolute constant $c_0$ with the following property. Let $\mathcal E$ be a
nonempty set of parity edges that are good for $g$, and let
$N\ge c_0\,|\mathcal E|\,\tmax(h)^2$ be an integer. Then there are columns
$X_e\in\{1,\dots,N\}$ for $e\in\mathcal E$ such that $(X_e)_{e\in L}$ is not bad for any
$L\subseteq\mathcal E$ with $2\le|L|\le4$.
\end{lemma}

\begin{proof}
Write $\tmax=\tmax(h)$ and $\nu=|\mathcal E|$. By Lemmas~\ref{lem:badvectors}
and~\ref{lem:onedouble}(a), (B1) contributes at most $2^{30}\tmax^2$ to $G_L$, and (B2)
and (B3) contribute at most $16\tmax$ and $11000\cdot4\tmax$. So $G_L\le c_1\tmax^2$ for
$|L|=2$ and $G_L\le c_1\tmax$ for $|L|\ge3$, with $c_1=2^{31}$. An edge $e$ lies in at most
$\nu^{|L|-1}$ sets $L$ of a given size. Put $c_0=48c_1$. For $N\ge c_0\nu\tmax^2$ we get
\[
 \sum_{L\ni e}G_LN^{-(|L|-1)}\le c_1\Bigl(\frac{\nu\tmax^2}{N}+\frac{\nu^2\tmax}{N^2}
 +\frac{\nu^3\tmax}{N^3}\Bigr)\le\frac{3c_1}{c_0}=\frac1{16},
\]
and Lemma~\ref{lem:local} applies.
\end{proof}

Columns without bad sets give a blackout without obstructions, whatever the other
singletons are. We state this for an interval of columns, since for odd $h$ we will use
several blocks with different sea rows. In a blackout of the strip we say that a column is
a \emph{double on $e$} if it is black in the 2 rows of $e$ and in no other row, and a
\emph{singleton in row $j$} if it is black only in row $j$.

\begin{lemma}[one block]\label{lem:block}
Let $\mathcal E$ be a set of parity edges that are good for $g$, and let
$(X_e)_{e\in\mathcal E}$ be integers such that $(X_e)_{e\in L}$ is not bad for any
$L\subseteq\mathcal E$ with $2\le|L|\le4$. Let $I\subseteq\ZZ$ be an interval and let $Z$
be a blackout of the strip with the following 3 properties for every column $x\in I$.
\begin{enumerate}[(1)]
\item If $x=X_e$ for some $e\in\mathcal E$, then column $x$ is a double on $e$.
\item If $x=X_e+a$ for some $e\in\mathcal E$ and $a\in A_e$, then column $x$ is a singleton
in row $1$ if $a<0$, and in row $g$ if $a>0$.
\item Otherwise column $x$ is a singleton in row $1$ or $g$.
\end{enumerate}
Then $Z$ contains no obstruction whose points all lie in columns of $I$.
\end{lemma}

The proof sorts an obstruction $Q$ by the set $L$ of the doubles it meets. For empty $L$ it
is excluded by Lemma~\ref{lem:sea}, for $|L|=1$ by Lemma~\ref{lem:onedouble}, and for
$|L|\ge2$ by (B2) and (B3). The condition (B1) makes the rules (1) and (2) consistent.

\begin{proof}
Since (B1) fails for all pairs, the columns $X_e$ are distinct, and (1) and (2) never apply
to the same column or give 2 different rules for it. Let $Q$ be an obstruction in the
columns of $I$ whose points are black. Let $L$ be the set of edges $e\in\mathcal E$ such
that column $X_e$ contains a point of $Q$. By (1), a point of $Q$ in a column $X_e$ with
$e\in L$ lies in a row of $e$. Every other point of $Q$ lies in a column that is not $X_f$
for any $f\in\mathcal E$, since otherwise $f\in L$. By (2) and (3), it is the only black
point of its column and lies in row $1$ or $g$.

Suppose first that $Q$ is a rival pair. Its 2 points lie in different columns. If $L$ is
empty, this contradicts Lemma~\ref{lem:sea}. If $L=\{e\}$, then $Q$ consists of a point
$(X_e,c)$ with $c\in e$ and a point in row $1$ or $g$, and its translate by $-X_e$ columns
contradicts Lemma~\ref{lem:onedouble}(c). If $L=\{e,f\}$, then $Q=\{(X_e,c),(X_f,c')\}$
with $c\in e$ and $c'\in f$, so (B2) holds for $L$.

Suppose now that $Q$ is a corner triple or a mixed quadruple. If $L$ is empty, this
contradicts Lemma~\ref{lem:sea}. Suppose that $|L|\ge2$. Then $|L|\le4$, since $Q$ has at
most 4 points. The columns $X_e$ with $e\in L$ are distinct, the first property in (B3) was
shown at the start of the proof, and the second property is the definition of $L$. So (B3)
holds for $L$, a contradiction. Suppose finally that $L=\{e\}$, and translate $Q$ by $-X_e$
columns to an obstruction $Q'$. Then $Q'$ is private to $e$. Hence every point of $Q'$
outside column $0$ lies in a column $a\in A_e$, and the corresponding point of $Q$ lies in
column $X_e+a$. This column is not a column $X_f$, so (2) applies to it, and this point is
in row $1$ if $a<0$ and in row $g$ if $a>0$. Thus $Q'$ is contained in the gadget
$\Gamma_e$, which contradicts Lemma~\ref{lem:onedouble}(b).
\end{proof}

With one pair of sea rows this already gives blackouts.

\begin{lemma}[one pair of sea rows]\label{lem:family}
Let $g=h$ for an even $h\ge4$, or $g=h-1$ for an odd $h\ge5$. Let $\mathcal F$ be a set of
parity edges that are good for $g$, with columns $X_e\in\{1,\dots,N\}$ such that
$(X_e)_{e\in L}$ is not bad for any $L\subseteq\mathcal F$ with $2\le|L|\le4$. Then for
every $m\ge N$ there is a valid blackout of the $h\times m$ grid with $m+|\mathcal F|$
points. For even $h$ every parity edge is good for $h$.
\end{lemma}

\begin{proof}
Here $g$ is even and $2g-1>h$. For $g=h$ every parity edge $\{r,s\}$ is good, since
$\min(r-1,h-g)=0$. Let $Z$ be the blackout of the strip in which column $X_e$ is a double
on $e$, column $X_e+a$ with $a\in A_e$ is a singleton in row $1$ if $a<0$ and in row $g$ if
$a>0$, and every other column is a singleton in row $1$. It satisfies the hypotheses of
Lemma~\ref{lem:block} with $I=\ZZ$, so it contains no obstruction. For $m\ge N$ let $S$ be
the set of points of $Z$ in the columns $1$ to $m$. Every column of $S$ is a singleton or a
double. The doubles are the $|\mathcal F|$ columns $X_e\le N\le m$, and their row pairs are
the edges of $\mathcal F$. Hence $|S|=m+|\mathcal F|$, and $S$ is valid by
Lemma~\ref{lem:reduction}.
\end{proof}

Together with the 4 blocks of Appendix~\ref{sec:appendix} this already gives the bound
$h^{2+o(1)}$, since $\tmax(h)=h^{o(1)}$~\cite[Theorem~315]{hardywright2008}.

\begin{proposition}[uniform bound]\label{prop:uniform}
There is an absolute constant $C_0$ such that $m_h\le C_0\,h^2\tmax(h)^2$ for every
$h\ge4$.
\end{proposition}

\begin{proof}
For even $h$, Lemmas~\ref{lem:placement} and~\ref{lem:family}, applied to all $q_h$
parity edges, give $m_h\le c_0\,q_h\,\tmax(h)^2+1$. For $h\in\{5,7\}$ we have
$m_h\le M_7=122$ by Proposition~\ref{thm:general}. For odd $h\ge9$, partition the parity
edges as in Lemma~\ref{lem:families}(a), apply Lemma~\ref{lem:placement} to each nonempty
$\mathcal E_i'$ with $N_i=\lceil c_0|\mathcal E_i|\,\tmax(h)^2\rceil$, and put $N_i=1$ for
empty $\mathcal E_i$. Then Lemma~\ref{lem:families}(b) gives
$m_h\le c_0\,q_h\,\tmax(h)^2+8+6h^2$, since $W_h\le h^2/4$.
\end{proof}

The loss is in the proof of Lemma~\ref{lem:placement}.
There the term (G1), the product of the numbers of fixed columns of 2 gadgets, was bounded
by a constant times $\tmax(h)^2$, and (G2) and (G3) by a constant times $\tmax(h)$. Both
are worst cases over the rows. In the rest of the section we replace $|A_e|$ by a weight
$u(e)$ that depends on the rows of $e$, replace the counts in (G2) and (G3) by their sums
over the rows of the partner, and place edges of nearly equal weight together. Then only
mean values of the divisor function enter, and $\tmax(h)^2$ becomes a power of $\log h$.

\subsection{Mean values of the divisor function}

Beyond the worst case $\tmax(h)$, the facts about $\tau$ that this section uses are that $\tau(ab)\le\tau(a)\tau(b)$
and that the mean of $\tau^j$ up to $x$ is at most a power of $1+\log x$. Write
$\lambda_h=1+\log h$.

\begin{lemma}\label{lem:divisor}
We have $\tau(ab)\le\tau(a)\tau(b)$ for all positive integers $a,b$, and for
$j\in\{0,1,2,3,4\}$ and every real $x\ge1$
\[
 \sum_{k\le x}\tau(k)^j\le x\,(1+\log x)^{2^j-1}.
\]
\end{lemma}

\begin{proof}
A divisor $d$ of $ab$ is $\gcd(d,a)$ times a divisor of $b$, which gives the first claim.
Put $S_j(x)=\sum_{k\le x}\tau(k)^j$ and $T_j(x)=\sum_{k\le x}\tau(k)^j/k$. By the first
claim $\tau(k)^{j+1}=\sum_{d\mid k}\tau(k)^j\le\sum_{dd'=k}\tau(d)^j\tau(d')^j$, so
\[
 S_{j+1}(x)\le\sum_{d\le x}\tau(d)^jS_j(x/d)\le x(1+\log x)^{2^j-1}T_j(x)
 \qquad\text{and}\qquad T_{j+1}(x)\le T_j(x)^2 ,
\]
and induction on $j$, starting from $\lfloor x\rfloor\le x$ and the harmonic sum, gives
$S_j(x)\le x(1+\log x)^{2^j-1}$ and $T_j(x)\le(1+\log x)^{2^j}$.
\end{proof}

All our sums over partners have the following form, in which one row runs over a full
range.

\begin{lemma}[form sums]\label{lem:formsum}
Let $F(r,s)=\alpha r+\beta s+\gamma$ with $\alpha,\beta\in\{0,\pm\frac12,\pm1\}$, not both
$0$, and a real $\gamma$, and suppose that $|F(r,s)|\le h$ for all rows $r,s$. Then for
$j\in\{1,2,4\}$
\[
 \sum_{\{r,s\}}\tau_0(F(r,s))^j\le2h^2\lambda_h^{2^j-1},
\]
where the sum is over all parity edges.
\end{lemma}

\begin{proof}
Let $\alpha\ne0$, and fix $s$. As $r$ runs over the odd rows, the values $F(r,s)$ are
distinct, so each integer $k$ with $1\le k\le h$ is the absolute value of at most 2 of
them. By Lemma~\ref{lem:divisor} the sum over $r$ is at most $2h\lambda_h^{2^j-1}$. There
are at most $h/2$ even rows $s$. The case $\beta\ne0$ is the same, with at most $(h+1)/2$
odd rows $r$ and $(h+1)h\le2h^2$.
\end{proof}

\subsection{Sea factors and normal edges}

By Lemma~\ref{lem:count}, each count $\gamma_T$ is at most a constant times $\tau$ of a
product of 2 numbers, which
we call factors, and each factor is an affine function of the rows of the edges involved,
with coefficients $0$, $\pm\frac12$, $\pm1$. A factor that contains a row of some edge can
be averaged over the rows of this edge. A factor made of 2 sea points only is $0$ or
$\pm(g-1)$, which no sum over rows averages, and $\tau(g-1)$ can be large.
Lemma~\ref{lem:seafactor} shows that such sea factors occur only together with a point in
one of a few rows or with 2 points whose rows have one of a few sums. The $O(h)$ edges that
can meet them are called not normal, and the uniform placement places them at a cost of
order $h\,\tmax(h)^2=o(h^2)$ columns. For $g=h$, and so for even $h$, there are no sea factors
and every edge is normal, so a reader interested in even $h$ can skip
Lemma~\ref{lem:seafactor}.

For real numbers $x,y$ put $\pi(x,y)=\tau(|xy|)$ if $x$ and $y$ are nonzero integers,
and $\pi(x,y)=0$ otherwise, so that $\pi(x,y)\le\tau_0(x)\tau_0(y)$ by
Lemma~\ref{lem:divisor}. Consider a list of types as in Lemma~\ref{lem:badvectors}, or the
types $(e,r)$, $(e,s)$, $1$, $g$ of the points of a private obstruction of $e=\{r,s\}$,
where the points in column $0$ are the points of $e$. By Lemma~\ref{lem:count}, the number
$\gamma_T$ is at most
\begin{equation}\label{eq:gT}
 2\pi(y_1-y_0,\,y_2-y_0)\qquad\text{or}\qquad
 4\pi(y,n_2)+4\pi(t,t)
\end{equation}
for a corner triple or a mixed quadruple, where the last term is only present for $y=0$. We
call $y_1-y_0$, $y_2-y_0$, $y$, $n_2$, and $t$ the \emph{factors} of the list. Each factor
is a difference of the rows of 2 points, or half of a sum of the rows of 4 points with
signs. So it is a linear function of the rows of the edges in the list, with the sea rows
as constants. The points of an obstruction are distinct, and a double has only 2 black
points, one in each of the 2 rows of its edge. So 2 points of a list in one column $X_e$
lie in different rows of $e$, and each row of an edge belongs to at most one point of a
factor. Hence no row of an edge cancels in a factor. Its coefficient
is $\pm1$ in a difference and $\pm\frac12$ in $n_2$ if a point in this row occurs in the
factor, and $0$ otherwise. A factor is a \emph{sea factor} if all its points
are sea points. The factor $n_2$ is not a sea factor, since a list contains a point
of an edge. We call a factor \emph{private to $e$} if it is not a sea factor and contains
no point of an edge other than $e$. Table~\ref{tab:factors} shows how the 3 types of
factors are bounded in the placement of a class (Lemma~\ref{lem:classes}).

\begin{table}[ht]
\centering
\small
\begin{tabular}{@{}lll@{}}
\toprule
factor & its points & bound\\
\midrule
private to $e$ & points of $e$ and sea points & $\pi(F_1,F_2)<u(e)$, definition of $u$\\
with a partner & a point of an edge $f\ne e$ & sum over $f$, Lemma~\ref{lem:formsum}\\
sea factor & sea points only & excluded or counted by Lemma~\ref{lem:seafactor}\\
\bottomrule
\end{tabular}
\caption{The 3 types of factors of a list of types for an edge $e$ and its partners, and
the bounds that the placement of a class uses for them.}
\label{tab:factors}
\end{table}

If 2 points of an obstruction lie in the 2 sea rows, their difference is a sea factor
$\pm(g-1)$. The next lemma shows that this is rare. The sea rows that we use are $g=h$ for
even $h$, and $g=h-1$ and $g=h-3$ for odd $h\ge9$ (Appendix~\ref{sec:appendix}). So from
now on we assume
\begin{equation}\tag{S}\label{eq:S}
 h-g\le3,\qquad\text{and}\qquad h\ge9\ \text{ if } g<h,
\end{equation}
so that $g\ge6$ in the second case. The first condition keeps the rows that
Lemma~\ref{lem:seafactor} produces at most $7$ and the number of row sums there at most $3$,
and $g\ge6$ means that the rows $2$ to $4$ are not sea rows. Lemmas~\ref{lem:private}
and~\ref{lem:classes} and the definition of normal edges below use~\eqref{eq:S}.

\begin{lemma}[sea factors]\label{lem:seafactor}
Let $Q$ be a corner triple or a mixed quadruple of the strip whose points lie in rows
$1$ to $g$.
\begin{enumerate}[(a)]
\item If $Q$ is a corner triple $(Q_0,Q_1,Q_2)$ and one of $Q_0,Q_1$ lies in row $1$ and
the other in row $g$, then $Q_0$ lies in row $1$ and $Q_2$ lies in a row from $2$ to
$h-g+1$. The same holds with $Q_1$ and $Q_2$ exchanged.
\item If $Q$ is a mixed quadruple and one of $A,B$ lies in row $1$ and the other in row
$g$, then the rows of $C$ and $D$ have the sum $g+1+2n_2$ with $1\le n_2\le h-g$. Neither of
them is row $1$, and if one is row $g$, the other is a row from $3$ to $2(h-g)+1$.
\item No mixed quadruple with $A,B$ in one row has one of $C,D$ in row $1$ and the other
in row $g$.
\end{enumerate}
In particular (a) and (b) do not occur for $g=h$.
\end{lemma}

\begin{proof}
(a) The fourth corner is $Q_1+Q_2-Q_0$. If $Q_0$ is in row $g$ and $Q_1$ in row $1$, its row
is $y_2+1-g\ge1$, so $y_2\ge g$, and then $y_2=g$ and the side $Q_0Q_2$ is horizontal. So
$Q_0$ is in row $1$ and the fourth corner is in row $y_2+g-1\le h$, where $y_2\ne1$.

(b) With $n$ as in Lemma~\ref{lem:mixedeq}, the points $A+n$ and $B+n$ lie in the rows
$1+n_2$ and $g+n_2$ of the strip, in some order, so $0\le n_2\le h-g$, and $n_2\ne0$ as in
the proof of Lemma~\ref{lem:count}(b). The rows of $C$ and $D$ have the sum $1+g+2n_2$. If
one of them is $1$, the other is $g+2n_2>g$. If one of them is $g$, the other is $1+2n_2$.

(c) The sum of the rows of $C$ and $D$ is twice the row of $A$ plus $2n_2$, which is even,
and $1+g$ is odd.
\end{proof}

So sea factors only occur for odd $h$, and then only together with a point in a row at
most $7$ or with 2 points of edges whose rows have one of at most 3 sums. We call a parity
edge $\{r,s\}$ that is good for $g$ \emph{normal} if $g=h$, or if $r,s\ge8$ and
$r+s\ne g+1+2j$ for $j=1,\dots,h-g$. At most $5(h+1)\le7h$ parity edges are not normal,
since each of the rows $1$ to $7$ lies in at most $(h+1)/2$ parity edges and each of the 3
sums is taken by at most $(h+1)/2$ of them.

\subsection{Weights and classes}

Lemma~\ref{lem:onedouble}(a) bounds $|A_e|$ by the worst case $\tmax(h)$ of
Lemma~\ref{lem:count}. By~\eqref{eq:gT}, the private obstructions of $e$ are in fact counted
by the numbers $\pi(F_1,F_2)$ for 2 factors $F_1,F_2$ in the rows $r,s,1,g$. So we bound
$|A_e|$ by the sum of these numbers over all pairs of forms that such factors can take, and
this sum is the weight of $e$. Let $\Phi$ be the set of the forms $u-u'$ and
$\frac12(u_1+u_2-u_3-u_4)$ with $u,u',u_i\in\{r,s,1,g\}$, as functions of $(r,s)$, in
which each of $r$ and $s$ occurs at most once and at least one of them occurs. There are
$38$ such forms. Their coefficients of $r$ and $s$ lie in $\{0,\pm\frac12,\pm1\}$ and are
not both $0$, and their absolute values are at most $h-1$ for all rows $r,s$. The
\emph{weight} of a parity edge $e=\{r,s\}$ is
\[
 u(e)=1+\sum_{F_1,F_2\in\Phi}\pi\bigl(F_1(r,s),F_2(r,s)\bigr),
\]
where the sum is over ordered pairs. A factor of a list that is private to $e$ is a form of
$\Phi$ in the 2 rows of $e$, since each row of $e$ belongs to at most one point of a
factor. So $\pi(F_1,F_2)<u(e)$ for any 2 factors $F_1,F_2$ that are private to $e$, and
in particular $\tau_0(F_1)\le\pi(F_1,F_1)<u(e)$. Since $\pi(x,y)\le\tmax(h)\le2h$ for
$|x|,|y|\le h$, we have $u(e)\le1+38^2\cdot2h\le2^{12}h$. For example, for $h=g=40$ the
weights of the $400$ parity edges lie between $1297$ and $9033$, with median $5753$, and
$\sum_eu(e)^2$ is $0.40$ times the value $400\cdot9033^2$ that the largest weight would
give. For $h=g=100$ this factor is $0.33$, and the placement by classes below gains this
factor over the worst case (the script \nolinkurl{papers/extremal/scripts/weights_example.py} in the
repository~\cite{repo} computes these numbers).

\begin{lemma}[private count]\label{lem:private}
Assume~\eqref{eq:S}. For every normal edge $e$ we have $|A_e|\le2^{15}\,u(e)$.
\end{lemma}

\begin{proof}
We repeat the proof of Lemma~\ref{lem:onedouble}(a) with the bound~\eqref{eq:gT}. Consider
a private corner triple or mixed quadruple of $e$ and its list of types, and a nonzero term
of~\eqref{eq:gT}. If a factor of this term is a sea factor, then its 2 points lie in the
rows $1$ and $g$, and Lemma~\ref{lem:seafactor} gives a point of $e$ in a row at most $7$,
or 2 points of $e$ whose rows have the sum $g+1+2n_2$, or a mixed quadruple that does not
exist. For a normal edge the first 2 cases do not occur. So all factors of the nonzero
terms are private to $e$, and~\eqref{eq:gT} is at most $8u(e)$. There are at most $4^3$
and $4^4$ lists of types, each obstruction has at most 4 translates with a point in column
$0$, and each translate has at most 3 other columns. This gives
$|A_e|\le(4^3\cdot2\cdot3\cdot2+4^4\cdot8\cdot4\cdot3)\,u(e)\le2^{15}u(e)$.
\end{proof}

By the Cauchy--Schwarz inequality the second moment of the weight is at most a constant
times a mean fourth power of $\tau$ at the forms of $\Phi$, which
Lemma~\ref{lem:formsum} bounds.

\begin{lemma}[moments]\label{lem:moments}
For every $h\ge3$ the weights of all parity edges satisfy
$\sum_eu(e)^2\le c_5\,h^2\lambda_h^{15}$, where $c_5=(1+38^2)(1+2\cdot38^2)$.
\end{lemma}

\begin{proof}
By the Cauchy--Schwarz inequality,
$u(e)^2\le(1+38^2)\bigl(1+\sum_{F_1,F_2}\pi(F_1(e),F_2(e))^2\bigr)$, and there are at
most $h^2$ parity edges. Since $\pi(x,y)\le\tau_0(x)\tau_0(y)$, we have
$\pi(F_1,F_2)^2\le\frac12\bigl(\tau_0(F_1)^4+\tau_0(F_2)^4\bigr)$. Each form of
$\Phi$ satisfies the hypotheses of Lemma~\ref{lem:formsum}, so
$\sum_e\tau_0(F(e))^4\le2h^2\lambda_h^{15}$ for each $F\in\Phi$. Summing over
the $38^2$ ordered pairs gives
$\sum_eu(e)^2\le(1+38^2)(h^2+38^2\cdot2h^2\lambda_h^{15})\le c_5h^2\lambda_h^{15}$.
\end{proof}

We have not tried to optimize the exponent $15$. It comes from the bound of
$\pi(F_1,F_2)^2$ by fourth powers of $\tau$, since the mean of $\tau^4$ up to $x$ is of
order $(\log x)^{15}$~\cite{tenenbaum2015}.

Why classes? The condition of Lemma~\ref{lem:local} for an edge $e$ contains the sum over
the partners $f$ of $|A_e||A_f|/N$. If edges of very different weights shared an interval,
the heaviest would set $N$ for all of them. In a class all weights agree up to a factor
$2$, so for a class of $\nu$ edges with weights about $\omega$ this sum is at most a constant
times $\omega^2\nu/N$, and the lengths $\omega^2\nu$ of all classes add up to at most the second
moment of the weight, as~\eqref{eq:classes} below shows.

Now let $\mathcal E$ be a set of normal edges. For $\omega=2^i$ with $i\ge0$, the \emph{class}
$\mathcal C_\omega$ consists of the edges $e\in\mathcal E$ with $\omega\le u(e)<2\omega$, and we put
$\nu_\omega=|\mathcal C_\omega|$. Since $u(e)\le2^{12}h$, at most $13+\log_2h$ classes are nonempty,
and
\begin{equation}\label{eq:classes}
 \sum_\omega\omega^2\nu_\omega\le\sum_{e\in\mathcal E}u(e)^2 .
\end{equation}

\begin{lemma}[placement of a class]\label{lem:classes}
There is an absolute constant $c_2$ with the following property. Assume~\eqref{eq:S}, let
$\mathcal C_\omega$ be a class of a set of normal edges, and let
$N\ge c_2\,(\omega^2\nu_\omega+h^2\lambda_h^3)$ be an integer. Then there are columns
$X_e\in\{1,\dots,N\}$ for $e\in\mathcal C_\omega$ such that $(X_e)_{e\in L}$ is not bad for any
$L\subseteq\mathcal C_\omega$ with $2\le|L|\le4$.
\end{lemma}

The term $\omega^2\nu_\omega$ of $N$ pays for the terms without a row of a partner, which the weight
of $e$ bounds, and $h^2\lambda_h^3$ pays for the sums over the partners. Where one factor
of a term is private to $e$, the Cauchy--Schwarz inequality inside the class bounds the sum
by the geometric mean of the 2.

\begin{proof}
Fix $e\in\mathcal C_\omega$. We bound $\sum_{L\ni e}G_LN^{-(|L|-1)}$ by a constant multiple of
$1/c_2$, where the constant is absolute, and then Lemma~\ref{lem:local} applies for large
$c_2$. Below, $c_*$ is an absolute constant that changes from line to line. We use the 3
bounds of Lemma~\ref{lem:badvectors}.

For (G1), Lemma~\ref{lem:private} gives $(|A_e|+1)(|A_f|+1)\le c_*\omega^2$ for every
$f\in\mathcal C_\omega$, and $c_*\omega^2\nu_\omega/N\le c_*/c_2$. For (G2), the differences number at
most $2\tau_0((c-c')^2)\le2\tau_0(c-c')^2$ for each of the 4 choices of $c\in e$ and
$c'\in f$, by Lemma~\ref{lem:divisor}. We sum over all parity edges $f$, and
Lemma~\ref{lem:formsum} gives at most $16h^2\lambda_h^3\le c_*N/c_2$.

For (G3) we first reduce the sum over the sets $L$ to sums over tuples of partners. Let
$k=|L|-1\in\{1,2,3\}$. A \emph{template} for $k$ is a list of types in which the edges are
replaced by the symbols $0,1,\dots,k$, so that each point has the type $1$, $g$, or
$(i,\text{odd})$ or $(i,\text{even})$ for a symbol $i$, and every symbol occurs. Given a
template $\sigma$ and distinct partners $f_1,\dots,f_k\in\mathcal C_\omega\setminus\{e\}$, write
$\sigma(e,f_1,\dots,f_k)$ for the list of types in which the symbol $0$ is replaced by $e$,
the symbol $i$ by $f_i$, and odd and even by the odd and the even row of the edge. Every pair
of a set $L\ni e$ and a list of types $T$ in (G3) arises in this way, since we can number
the partners in the order in which they first occur in $T$. There are at most
$10^3+10^4$ templates for each $k$, so
\[
 \sum_{L\ni e}\ \sum_T\gamma_T\,N^{-(|L|-1)}\le\sum_{k=1}^3\ \sum_\sigma\ N^{-k}
 \sum_{f_1,\dots,f_k}\gamma_{\sigma(e,f_1,\dots,f_k)},
\]
where $\sigma$ runs over the templates for $k$ and $(f_1,\dots,f_k)$ over the tuples of
distinct edges of $\mathcal C_\omega\setminus\{e\}$. Hence it suffices to show that for each $k$
and each template the inner sum, divided by $N^k$, is at most $c_*/c_2$. Fix $k$ and
$\sigma$, write $|L|=k+1$, and treat the terms of~\eqref{eq:gT} separately. By Lemma~\ref{lem:seafactor}(c), the term $4\pi(t,t)$ is
nonzero only if $t$ is not a sea factor. By Table~\ref{tab:factors} each factor is private
to $e$, contains a row of a partner, or is a sea factor, so the following 4 cases cover
every term.

\emph{All factors of the term are private to $e$.} The term is at most $4u(e)<8\omega$, and
there are at most $\nu_\omega^{|L|-1}$ choices of the partners. Since $N\ge c_2\omega^2\nu_\omega$ and
$\omega\ge1$, the quotient by $N^{|L|-1}$ is at most $c_*/c_2$.

\emph{One factor $F_1$ is private to $e$, and the other factor $F_2$ contains a row of a
partner $f^*$.} The term is at most $4\tau_0(F_1)\tau_0(F_2)$, and $\tau_0(F_1)<u(e)<2\omega$.
Fix the rows of all points of the list that are not points of $f^*$. Then
$F_2=\alpha r^*+\beta s^*+\gamma$, where $r^*$ and $s^*$ are the odd and the even row of
$f^*$ and $\gamma$ is fixed. Since no row cancels, $\alpha$ and $\beta$ lie in
$\{0,\pm\frac12,\pm1\}$ and are not both $0$, and $|F_2|\le h$ for all rows since $F_2$ is a
difference of 2 rows or half of a signed sum of 4 rows. So $F_2$ is a form as in
Lemma~\ref{lem:formsum}, and by the Cauchy--Schwarz inequality
\[
 \sum_{f^*\in\mathcal C_\omega}\tau_0(F_2)\le\nu_\omega^{1/2}\Bigl(\sum_{f^*}\tau_0(F_2)^2\Bigr)^{1/2}
 \le\nu_\omega^{1/2}\bigl(2h^2\lambda_h^3\bigr)^{1/2},
\]
where the second sum is over all parity edges. The other $|L|-2$ partners have at most
$\nu_\omega^{|L|-2}$ choices. So the sum of the term over the partners is at most
$8\omega\,\nu_\omega^{|L|-2}\nu_\omega^{1/2}(2h^2\lambda_h^3)^{1/2}\le12\,\nu_\omega^{|L|-2}(\omega^2\nu_\omega)^{1/2}
(h^2\lambda_h^3)^{1/2}$. Since $N\ge c_2\omega^2\nu_\omega$ and
$N\ge c_2(\omega^2\nu_\omega)^{1/2}(h^2\lambda_h^3)^{1/2}$, the quotient by $N^{|L|-1}$ is at most
$12/c_2$.

\emph{No factor is private to $e$ and none is a sea factor.} Then each factor contains a
row of a partner, and the term is at most $4\tau_0(F_1)\tau_0(F_2)$, or $4\tau_0(t)^2$. We
sum over all $(|L|-1)$-tuples of parity edges. If both factors contain a row of one partner,
the Cauchy--Schwarz inequality and Lemma~\ref{lem:formsum} with $j=2$, applied to this
partner with the others fixed, give at most $8q_h^{|L|-2}\cdot2h^2\lambda_h^3$. Otherwise
no partner has a row in both factors. Take a partner $f_1$ with a row in $F_1$ and a
partner $f_2$ with a row in $F_2$, and fix the other partners. Then $F_1$ does not depend
on $f_2$ and $F_2$ does not depend on $f_1$, so the sum over $f_1$ and $f_2$ is the product
of 2 sums, and Lemma~\ref{lem:formsum} with $j=1$ gives at most
$4(2h^2\lambda_h)^2q_h^{|L|-3}\le c_*q_h^{|L|-2}h^2\lambda_h^3$, since $h^2\le5q_h$. Since $N\ge c_2h^2\lambda_h^3$ and $q_h\le h^2$, the quotient is at most
$c_*/c_2$.

\emph{A factor is a sea factor.} We apply Lemma~\ref{lem:seafactor}. In (a) the third
point lies in a row from $2$ to $4$, so it is neither a sea point nor a point of a normal
edge, and this case does not occur. In (b) the points $C$ and $D$ are not sea points, since
the other one would lie in a row at most $7$. So they are points of 2 normal edges, and
since $A$ and $B$ are sea points, $|L|=2$. The 2 edges are different, since the sum of the
2 rows of a normal edge is not $g+1+2n_2$. So one of $C,D$ is a point of the partner $f$,
and its row takes at most 3 values. Hence at most $3(h+1)/2$ partners $f$ contribute, each
at most $4\tmax(h)\le8h$, and the quotient is at most $c_*/c_2$ since $N\ge c_2h^2$.
\end{proof}

Intervals of different classes do not interact if they are far apart.

\begin{lemma}[separation]\label{lem:separation}
Let $\mathcal E=\mathcal E^1\cup\dots\cup\mathcal E^J$ be a set of parity edges that are
good for $g$, with columns $X_e$ such that no subset of one $\mathcal E^j$ is bad. Suppose
that the columns of $\mathcal E^j$ lie in an interval $\mathcal I_j$, and that any 2 of these
intervals are more than $4W_h$ columns apart. Then no $L\subseteq\mathcal E$ with
$2\le|L|\le4$ is bad.
\end{lemma}

\begin{proof}
Let $L$ contain edges $e$ and $f$ with columns in different intervals. Then (B1) fails for
$L$, since $A_e^*$ and $A_f^*$ lie in $[-2W_h,2W_h]$ by Lemma~\ref{lem:onedouble}(a). A
rival pair consists of 2 corners of a tilted rectangle, whose span is at most $W_h$, so
(B2) fails. In (B3) the columns $X_e$ and $X_f$ contain points of one obstruction, which
lies in $2W_h+1$ consecutive columns by Lemma~\ref{lem:obswidth}, so (B3) fails as well.
\end{proof}

\begin{proposition}\label{prop:polylog}
There is an absolute constant $c_3$ such that for every even $h\ge4$, every odd $h\ge9$,
and every $m\ge c_3\,h^2\lambda_h^{15}$ there is a valid blackout of the $h\times m$
grid with $m+q_h$ points.
\end{proposition}

\begin{proof}[Proof for even $h$]
Take $g=h$. All $q_h$ parity edges are good for $h$ and normal. Let $\omega_1<\dots<\omega_J$ be the
numbers $\omega$ with a nonempty class $\mathcal C_\omega$, put
$N_j=\lceil c_2(\omega_j^2\nu_{\omega_j}+h^2\lambda_h^3)\rceil$, and let
$\mathcal I_1,\dots,\mathcal I_J$ be consecutive intervals of the lengths $N_1,\dots,N_J$,
starting at column $1$, with $8W_h$ columns between $\mathcal I_j$ and $\mathcal I_{j+1}$.
Lemma~\ref{lem:classes} gives columns in $\mathcal I_j$ for the edges of
$\mathcal C_{\omega_j}$, since the conditions (B1) to (B3) are not affected by a translation.
By Lemma~\ref{lem:separation} no set of parity edges is bad, so Lemma~\ref{lem:family}
gives valid blackouts with $m+q_h$ points for every $m\ge N$, where $N$ is the last column
of $\mathcal I_J$. By~\eqref{eq:classes}, Lemma~\ref{lem:moments}, $J\le13+\log_2h\le
13\lambda_h$, and $8W_h\le2h^2$,
\[
 N\le c_2\sum_eu(e)^2+J\,(c_2h^2\lambda_h^3+1+2h^2)\le c_4\,h^2\lambda_h^{15}
\]
for an absolute constant $c_4$. So the proposition holds for even $h$ with every
$c_3\ge c_4$.
\end{proof}

For odd $h$ the row $g=h$ is not allowed in Lemma~\ref{lem:sea}, and no single even row
$g$ makes all parity edges good. We use 4 blocks, with the sea rows $\{1,h-1\}$,
$\{1,h-3\}$, and their images $\{2,h\}$ and $\{4,h\}$ under the reflection of the rows. In
each block the normal edges are placed by classes as above, and the at most $7h$ other
edges get one more interval by Lemma~\ref{lem:placement}, whose length is of order
$h\,\tmax(h)^2$. The weights, Lemma~\ref{lem:private}, Lemma~\ref{lem:moments} and
Lemma~\ref{lem:classes} hold for each of these values of $g$. We give this proof in
Appendix~\ref{sec:appendix}, where we also fix $c_3$.

\begin{proof}[Proof of Theorem~\ref{thm:threshold}]
By Theorem~\ref{thm:rowbound} we only need valid blackouts with $m+q_h$ points. For
$h\ge3$ we have $\lambda_h\le2\log h$. So for the $h$ of Proposition~\ref{prop:polylog}
these blackouts exist for $m\ge2^{15}c_3\,\ubound$. For $h\in\{3,5,7\}$ they exist for
$m\ge M_h$ by Proposition~\ref{thm:general}, where $M_h\le M_7=122$, and $\ubound$ is
increasing in $h\ge3$. Hence the theorem holds with
$C=\max\bigl(2^{15}c_3,\;122/(9(\log3)^{15})\bigr)$.
\end{proof}

The constants are far from optimal. The constant $c_0$ of Lemma~\ref{lem:placement} is
about $10^{11}$, while a
first-fit version of the placement gives valid blackouts with $m+q_h$ points of width
$2919$ at $h=16$, where $M_{16}=3655$ (Section~S3 of the supplement).

\section{Open problems}\label{sec:open}

\begin{enumerate}[(1),leftmargin=*]
\item \emph{The order of the threshold.} Is $m_h=O(h^2)$? The main loss of our method is the second
moment of the weight, which we bound by a constant times $h^2\lambda_h^{15}$
(Lemma~\ref{lem:moments}), and a smaller loss is the separators of $8W_h$ columns between
up to $13+\log_2h$ classes. Since the mean values of the powers of $\tau$ are powers of
$\log$, we do not expect the method to give $O(h^2)$. The first
height with unknown $m_h$ is $h=7$, where $13\le m_7\le21$ (Section~S2 of the supplement).
\item \emph{Windows.} Is $w(h)<q_h$ for every $h\ge5$? Is $w(h)=O(h)$? We have $w(h)=h$ for
$4\le h\le12$ and $w(14)\ge15$ (Section~\ref{sec:windows}). Any bound $w(h)<q_h$ gives
$m_h>q_h$, which we do not know for $h\ge14$, and for $h=13$ we know it only from a
certificate that one of our 2 checkers could read (Section~S1 of the supplement). A bound
$w(h)\le ch$ would give $m_h\ge q_h+h/(4c)-O(1)$.
\item \emph{Square grids.} What is the order of growth of $f(n,n)$? For $n\ge3$,
Lemma~\ref{lem:girth} and a bound of Neuwirth~\cite[Corollary~16]{neuwirth2001} give
$f(n,n)<n^{4/3}+\tfrac23\,n$, which is the right order for axis-aligned rectangles
alone~\cite{benson1966}. We know $f(n,n)\le2n$ for $n\le7$ and $f(8,8)\ge17$
(Section~S2 of the supplement).
\end{enumerate}

\subsection*{Acknowledgements}

I thank Peter Kagey for posing the problem, for discussing its early stages with me,
including the case of 2 rows and the first graph-theoretic approach to the narrow grids,
and for encouraging me to write up the results and to submit the sequences to the OEIS.
The design of the figures follows the figure in his posting of Problem~001~\cite{kagey001}.

\subsection*{Use of AI tools}

The Lean development described in Section~S7 of the supplement was written with the
assistance of GPT Astra 6.1. I wrote the outline of each file, including the definitions
and the statements of the theorems, and the model filled in the proofs, which the Lean
kernel checks. I wrote the Python scripts that generate and check the SAT instances and
the explicit blackouts and revised them with the same tool, and their outputs are checked
as described in Appendix~\ref{sec:verify}. I also used Fable 5.2 to proofread the
manuscript for grammar and typographical errors, and to check proofs and references. All
results, proofs and text of the paper are my own, and I have verified every argument and
every cited source.

\appendix
\section{The explicit construction}\label{sec:general}

For $h=3,5,7$ Theorem~\ref{thm:threshold} rests on the next proposition, which we prove
with doubles that are so far apart that no tilted rectangle reaches 2 of them. Between the doubles every singleton is black in row $1$ or in
row $h$, which we call the \emph{sea rows} of this construction, and the sea row changes at
every double. The 2 white corners of a tilted rectangle with 2 black corners then lie on
the 2 sides of a double, where the sea rows differ, or on one side of it and off the sea
row of that side, and this separates its presentation from that of every other rectangle.

\begin{proposition}[explicit construction]\label{thm:general}
Let $h\ge3$ and put $M_h=q_h+(q_h-1)W_h$. Then $f(h,m)=m+q_h$ for every $m\ge M_h$.
\end{proposition}

\begin{figure}[ht]
\centering
\begin{tikzpicture}[x=0.62cm,y=0.62cm,baseline=(current bounding box.north)]
  \begin{scope}[xshift=0.000cm]
    \draw[black,line width=0.25pt,dash pattern=on 0.93pt off 0.93pt] (1,-1) -- (15,-1) (1,-2) -- (15,-2) (1,-3) -- (15,-3) (1,-4) -- (15,-4) (1,-1) -- (1,-4) (2,-1) -- (2,-4) (3,-1) -- (3,-4) (4,-1) -- (4,-4) (5,-1) -- (5,-4) (6,-1) -- (6,-4) (7,-1) -- (7,-4) (8,-1) -- (8,-4) (9,-1) -- (9,-4) (10,-1) -- (10,-4) (11,-1) -- (11,-4) (12,-1) -- (12,-4) (13,-1) -- (13,-4) (14,-1) -- (14,-4) (15,-1) -- (15,-4);
    \filldraw[fill=kgray,draw=black,line width=0.37pt] (1,-1) circle (0.3);
    \draw[black,line width=0.37pt] (0.788,-0.788) -- (1.212,-1.212) (0.788,-1.212) -- (1.212,-0.788);
    \filldraw[fill=white,draw=black,line width=0.37pt] (2,-1) circle (0.3);
    \filldraw[fill=white,draw=black,line width=0.37pt] (3,-1) circle (0.3);
    \filldraw[fill=white,draw=black,line width=0.37pt] (4,-1) circle (0.3);
    \filldraw[fill=kgray,draw=black,line width=0.37pt] (5,-1) circle (0.3);
    \draw[black,line width=0.37pt] (4.788,-0.788) -- (5.212,-1.212) (4.788,-1.212) -- (5.212,-0.788);
    \filldraw[fill=kgray,draw=black,line width=0.37pt] (6,-1) circle (0.3);
    \draw[black,line width=0.37pt] (5.788,-0.788) -- (6.212,-1.212) (5.788,-1.212) -- (6.212,-0.788);
    \filldraw[fill=kgray,draw=black,line width=0.37pt] (7,-1) circle (0.3);
    \draw[black,line width=0.37pt] (6.788,-0.788) -- (7.212,-1.212) (6.788,-1.212) -- (7.212,-0.788);
    \filldraw[fill=kgray,draw=black,line width=0.37pt] (8,-1) circle (0.3);
    \draw[black,line width=0.37pt] (7.788,-0.788) -- (8.212,-1.212) (7.788,-1.212) -- (8.212,-0.788);
    \filldraw[fill=white,draw=black,line width=0.37pt] (9,-1) circle (0.3);
    \filldraw[fill=white,draw=black,line width=0.37pt] (10,-1) circle (0.3);
    \filldraw[fill=white,draw=black,line width=0.37pt] (11,-1) circle (0.3);
    \filldraw[fill=white,draw=black,line width=0.37pt] (12,-1) circle (0.3);
    \filldraw[fill=white,draw=black,line width=0.37pt] (13,-1) circle (0.3);
    \filldraw[fill=kgray,draw=black,line width=0.37pt] (14,-1) circle (0.3);
    \draw[black,line width=0.37pt] (13.788,-0.788) -- (14.212,-1.212) (13.788,-1.212) -- (14.212,-0.788);
    \filldraw[fill=kgray,draw=black,line width=0.37pt] (15,-1) circle (0.3);
    \draw[black,line width=0.37pt] (14.788,-0.788) -- (15.212,-1.212) (14.788,-1.212) -- (15.212,-0.788);
    \filldraw[fill=white,draw=black,line width=0.37pt] (1,-2) circle (0.3);
    \filldraw[fill=white,draw=black,line width=0.37pt] (2,-2) circle (0.3);
    \filldraw[fill=white,draw=black,line width=0.37pt] (3,-2) circle (0.3);
    \filldraw[fill=white,draw=black,line width=0.37pt] (4,-2) circle (0.3);
    \filldraw[fill=white,draw=black,line width=0.37pt] (5,-2) circle (0.3);
    \filldraw[fill=white,draw=black,line width=0.37pt] (6,-2) circle (0.3);
    \filldraw[fill=white,draw=black,line width=0.37pt] (7,-2) circle (0.3);
    \filldraw[fill=white,draw=black,line width=0.37pt] (8,-2) circle (0.3);
    \filldraw[fill=kgray,draw=black,line width=0.37pt] (9,-2) circle (0.3);
    \draw[black,line width=0.37pt] (8.788,-1.788) -- (9.212,-2.212) (8.788,-2.212) -- (9.212,-1.788);
    \filldraw[fill=white,draw=black,line width=0.37pt] (10,-2) circle (0.3);
    \filldraw[fill=white,draw=black,line width=0.37pt] (11,-2) circle (0.3);
    \filldraw[fill=white,draw=black,line width=0.37pt] (12,-2) circle (0.3);
    \filldraw[fill=kgray,draw=black,line width=0.37pt] (13,-2) circle (0.3);
    \draw[black,line width=0.37pt] (12.788,-1.788) -- (13.212,-2.212) (12.788,-2.212) -- (13.212,-1.788);
    \filldraw[fill=white,draw=black,line width=0.37pt] (14,-2) circle (0.3);
    \filldraw[fill=white,draw=black,line width=0.37pt] (15,-2) circle (0.3);
    \filldraw[fill=kgray,draw=black,line width=0.37pt] (1,-3) circle (0.3);
    \draw[black,line width=0.37pt] (0.788,-2.788) -- (1.212,-3.212) (0.788,-3.212) -- (1.212,-2.788);
    \filldraw[fill=white,draw=black,line width=0.37pt] (2,-3) circle (0.3);
    \filldraw[fill=white,draw=black,line width=0.37pt] (3,-3) circle (0.3);
    \filldraw[fill=white,draw=black,line width=0.37pt] (4,-3) circle (0.3);
    \filldraw[fill=white,draw=black,line width=0.37pt] (5,-3) circle (0.3);
    \filldraw[fill=white,draw=black,line width=0.37pt] (6,-3) circle (0.3);
    \filldraw[fill=white,draw=black,line width=0.37pt] (7,-3) circle (0.3);
    \filldraw[fill=white,draw=black,line width=0.37pt] (8,-3) circle (0.3);
    \filldraw[fill=kgray,draw=black,line width=0.37pt] (9,-3) circle (0.3);
    \draw[black,line width=0.37pt] (8.788,-2.788) -- (9.212,-3.212) (8.788,-3.212) -- (9.212,-2.788);
    \filldraw[fill=white,draw=black,line width=0.37pt] (10,-3) circle (0.3);
    \filldraw[fill=white,draw=black,line width=0.37pt] (11,-3) circle (0.3);
    \filldraw[fill=white,draw=black,line width=0.37pt] (12,-3) circle (0.3);
    \filldraw[fill=white,draw=black,line width=0.37pt] (13,-3) circle (0.3);
    \filldraw[fill=white,draw=black,line width=0.37pt] (14,-3) circle (0.3);
    \filldraw[fill=white,draw=black,line width=0.37pt] (15,-3) circle (0.3);
    \filldraw[fill=white,draw=black,line width=0.37pt] (1,-4) circle (0.3);
    \filldraw[fill=kgray,draw=black,line width=0.37pt] (2,-4) circle (0.3);
    \draw[black,line width=0.37pt] (1.788,-3.788) -- (2.212,-4.212) (1.788,-4.212) -- (2.212,-3.788);
    \filldraw[fill=kgray,draw=black,line width=0.37pt] (3,-4) circle (0.3);
    \draw[black,line width=0.37pt] (2.788,-3.788) -- (3.212,-4.212) (2.788,-4.212) -- (3.212,-3.788);
    \filldraw[fill=kgray,draw=black,line width=0.37pt] (4,-4) circle (0.3);
    \draw[black,line width=0.37pt] (3.788,-3.788) -- (4.212,-4.212) (3.788,-4.212) -- (4.212,-3.788);
    \filldraw[fill=kgray,draw=black,line width=0.37pt] (5,-4) circle (0.3);
    \draw[black,line width=0.37pt] (4.788,-3.788) -- (5.212,-4.212) (4.788,-4.212) -- (5.212,-3.788);
    \filldraw[fill=white,draw=black,line width=0.37pt] (6,-4) circle (0.3);
    \filldraw[fill=white,draw=black,line width=0.37pt] (7,-4) circle (0.3);
    \filldraw[fill=white,draw=black,line width=0.37pt] (8,-4) circle (0.3);
    \filldraw[fill=white,draw=black,line width=0.37pt] (9,-4) circle (0.3);
    \filldraw[fill=kgray,draw=black,line width=0.37pt] (10,-4) circle (0.3);
    \draw[black,line width=0.37pt] (9.788,-3.788) -- (10.212,-4.212) (9.788,-4.212) -- (10.212,-3.788);
    \filldraw[fill=kgray,draw=black,line width=0.37pt] (11,-4) circle (0.3);
    \draw[black,line width=0.37pt] (10.788,-3.788) -- (11.212,-4.212) (10.788,-4.212) -- (11.212,-3.788);
    \filldraw[fill=kgray,draw=black,line width=0.37pt] (12,-4) circle (0.3);
    \draw[black,line width=0.37pt] (11.788,-3.788) -- (12.212,-4.212) (11.788,-4.212) -- (12.212,-3.788);
    \filldraw[fill=kgray,draw=black,line width=0.37pt] (13,-4) circle (0.3);
    \draw[black,line width=0.37pt] (12.788,-3.788) -- (13.212,-4.212) (12.788,-4.212) -- (13.212,-3.788);
    \filldraw[fill=white,draw=black,line width=0.37pt] (14,-4) circle (0.3);
    \filldraw[fill=white,draw=black,line width=0.37pt] (15,-4) circle (0.3);
    \node[lab] at (1,-0.45) {1};
    \node[lab] at (2,-0.45) {2};
    \node[lab] at (3,-0.45) {3};
    \node[lab] at (4,-0.45) {4};
    \node[lab] at (5,-0.45) {5};
    \node[lab] at (6,-0.45) {6};
    \node[lab] at (7,-0.45) {7};
    \node[lab] at (8,-0.45) {8};
    \node[lab] at (9,-0.45) {9};
    \node[lab] at (10,-0.45) {10};
    \node[lab] at (11,-0.45) {11};
    \node[lab] at (12,-0.45) {12};
    \node[lab] at (13,-0.45) {13};
    \node[lab] at (14,-0.45) {14};
    \node[lab] at (15,-0.45) {15};
    \node[lab] at (0.45,-1) {1};
    \node[lab] at (0.45,-2) {2};
    \node[lab] at (0.45,-3) {3};
    \node[lab] at (0.45,-4) {4};
  \end{scope}
\end{tikzpicture}%

\caption{The blackout of Proposition~\ref{thm:general} for $h=4$ and $m=15$, with the 4
edges of the complete bipartite graph between $\{1,2\}$ and $\{3,4\}$. Here $W_4+1=4$.}
\label{fig:seas}
\end{figure}
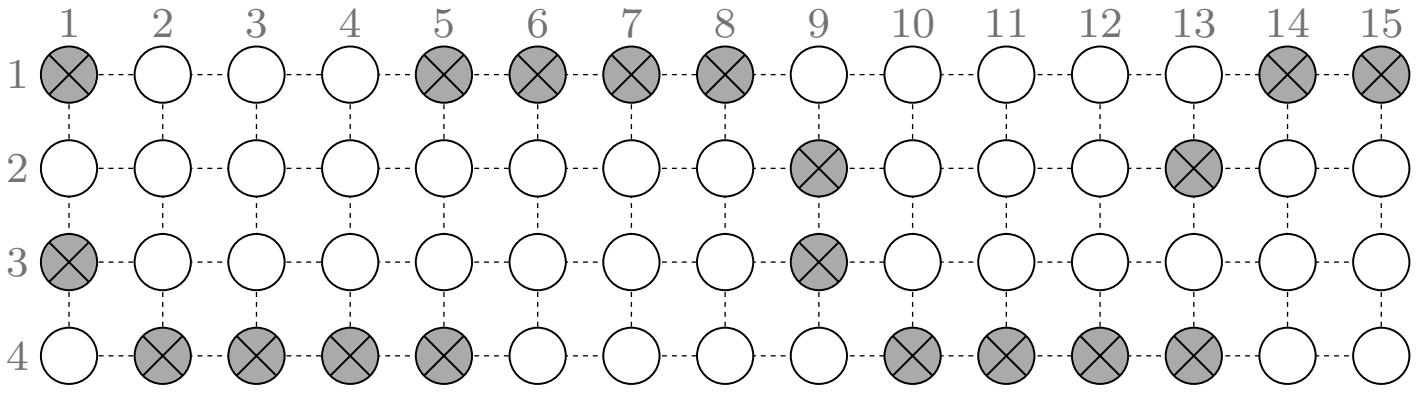

\begin{proposition}[alternating seas]\label{prop:seas}
Let $h\ge3$ and let $H$ be a triangle-free graph on the rows with edges $e_1,\dots,e_q$,
where $q\ge1$. Let $Z$ be the blackout of the $h\times m$ grid with the following columns.
The columns $p_1<\dots<p_q$ are doubles, where column $p_j$ is black in the 2 rows of $e_j$
and $p_{j+1}-p_j\ge W_h+1$. Every other column is a singleton that is black in a sea row.
This row is $1$ to the left of $p_1$, and it switches between $1$ and $h$ at every double.
Then $Z$ is valid and $|Z|=m+q$ (Figure~\ref{fig:seas}).
\end{proposition}

The proof uses 3 simple facts about the corners of a tilted rectangle.

\begin{lemma}\label{lem:facts}
Let $R$ be a tilted rectangle of the $h\times m$ grid.
\begin{enumerate}[(F1)]
\item $R$ has at most 1 corner in row $1$ and at most 1 corner in row $h$.
\item If $R$ has corners in row $1$ and in row $h$, then they are opposite.
\item Two corners of $R$ in one column are opposite, and so are 2 corners in one row.
\end{enumerate}
\end{lemma}

\begin{proof}
(F1) follows from Lemma~\ref{lem:leftmost}, since a corner in row $1$ lies in the smallest
row of $R$. (F3) holds since a vertical or a horizontal side would make $R$ axis-aligned.
For (F2), suppose that the 2 corners are adjacent. The other 2 corners are their translates
by a nonzero vector $n=(n_1,n_2)$ perpendicular to the side. Staying in the grid requires
$n_2\ge0$ at row $1$ and $n_2\le0$ at row $h$, so $n$ is horizontal and the side is
vertical, a contradiction.
\end{proof}

\begin{proof}[Proof of Proposition~\ref{prop:seas}]
Each double adds 1 point to a column, so $|Z|=m+q$. We check the 3 conditions of
Lemma~\ref{lem:criterion}.

\emph{Condition (i).} Only doubles have 2 black rows, and their pairs are distinct, so
$G_Z$ has no cycle of length $4$. A cycle $r_a\,c_x\,r_b\,c_y\,r_c\,c_z$ would need doubles
on $\{a,b\}$, $\{b,c\}$, and $\{a,c\}$, a triangle in $H$.

\emph{The black corners of a tilted rectangle.} Let $R$ be a tilted rectangle. Its
\emph{column range} consists of all columns from its smallest to its largest column. The
span of $R$ is at most $W_h$ (Lemma~\ref{lem:span}), so its column range contains at most 1
double. We claim the following 3 statements.
\begin{enumerate}[(S1)]
\item $R$ has at most 2 black corners, so condition (ii) holds.
\item If $R$ has 2 opposite black corners, then its 2 white corners lie in rows $2$ to $h-1$,
one of them to the left and the other to the right of the double in the column range of
$R$.
\item If $R$ has 2 adjacent black corners, then both white corners of $R$ lie on one side
of the double in the column range of $R$. On this side the singletons in the column range
are black in one sea row, and the white corners are not in that row.
\end{enumerate}
With no double in the column range, all black points there lie in one sea row, and $R$ has
at most 1 black corner by (F1). Otherwise, shift the double to column $0$ and write its
black rows as $a<b$. Reflecting the rows if needed, we can assume that the singletons in
the column range of $R$ are black in row $1$ to the left of column $0$ and in row $h$ to
the right.

Let $K$ be the set of black corners of $R$. By (F1), the elements of $K$ can only be one
point $u=(x_1,1)$ with $x_1<0$, one point $v=(x_2,h)$ with $x_2>0$, and points $(0,c)$ with
$c\in\{a,b\}$. A corner $(0,1)$ excludes $u$, and a corner $(0,h)$ excludes $v$. We go
through the sets $K$ with $|K|\ge2$ and find the other corners of $R$ in each case.
\begin{enumerate}[(K1)]
\item $K=\{u,v\}$. These corners are opposite by (F2). The other diagonal has midpoint
$\bigl(\frac{x_1+x_2}2,\frac{1+h}2\bigr)$ and endpoints at this midpoint plus and minus a
vector $w$ with $|w|^2=\frac14\bigl((x_2-x_1)^2+(h-1)^2\bigr)$. By (F1) the endpoints lie in
rows $2$ to $h-1$. Hence $|w_2|\le\frac{h-3}2$ and $w_1^2>\frac14(x_2-x_1)^2$, so one
endpoint lies to the left of column $x_1$ and the other to the right of column $x_2$.
\item $K=\{(0,a),(0,b)\}$. These corners are opposite by (F3). The other diagonal has
midpoint $\bigl(0,\frac{a+b}2\bigr)$ and length $b-a$, and it is not vertical. Hence its
endpoints lie in columns $-w_1$ and $w_1$ for some $w_1\ne0$, and in rows strictly between
$a$ and $b$.
\item $K=\{u,d\}$ with $d=(0,c)$, and $u,d$ are opposite. Here $c\ge2$ by (F1). The other
diagonal has midpoint $\bigl(\frac{x_1}2,\frac{1+c}2\bigr)$ and endpoints at this midpoint
plus and minus a vector $w$ with $|w|^2=\frac14\bigl(x_1^2+(c-1)^2\bigr)$. The endpoints
are not in row $1$ by (F1). They are not in row $h$ by (F2), since the corner opposite to
$u$ is $d$. They are not in column $0$ by (F3), for the same reason. Since their rows are
at least $2$, we get $|w_2|\le\frac{c-3}2$. In particular $c\ge3$, and
$w_1^2>\frac14x_1^2$. Thus one endpoint
lies to the right of column $0$ and the other to the left of column $x_1$.
\item $K=\{u,d\}$ with $d=(0,c)$, and $u,d$ are adjacent. Again $c\ge2$. The side $d-u$ is
$(|x_1|,c-1)$, and the other corners are $u+n$ and $d+n$ with $n=\lambda\,(-(c-1),|x_1|)$
for some real $\lambda\ne0$. The corner $u+n$ lies in row $1+\lambda|x_1|$, so $\lambda>0$.
Hence both corners lie in columns to the left of column $0$ and in rows at least $2$.
\item $K=\{v,d\}$ with $d=(0,c)$. The half turn $(x,j)\mapsto(-x,h+1-j)$ exchanges the 2
sea rows and fixes column $0$. It reduces this case to (K3) or (K4).
\item $|K|\ge3$. This is impossible. If $K$ contains $(0,a)$ and $(0,b)$, then the other 2
corners lie in rows strictly between $a$ and $b$ by (K2), so they are neither $u$ nor $v$,
and they are not in column $0$. Otherwise $K=\{u,d,v\}$ with $d=(0,c)$. Then $u$ and $v$
are opposite by (F2) and $d$ is adjacent to both. So $(u-d)\cdot(v-d)=0$, that is
$x_1x_2=(c-1)(h-c)$. The left side is negative and the right side is not.
\end{enumerate}
In (K1) to (K4), the 2 other corners lie in columns different from $0$ and in rows $2$ to
$h-1$, or to the left of column $0$ and in rows at least $2$. The singletons in these
columns are black only in row $1$ or only in row $h$, so the 2 other corners are white, and
by (K5) the same holds in the reflected cases. This proves (S1) by (K6), (S2) by (K1) to
(K3), and (S3) by (K4).

\emph{Condition (iii).} Let $(R_1,R_2)$ be a mixed pair with common corners $p,q$ whose
support is black. A tilted rectangle of the pair has 2 black corners in the support, so its
corners $p,q$ are white by (S1).

Suppose that $R_1$ is axis-aligned. Then $R_2$ is tilted with 2 opposite black corners. By
(S2), $p$ and $q$ lie in different columns $x<z$ on the 2 sides of the double of $R_2$, so
the side $pq$ of $R_1$ is horizontal. The other 2 corners of $R_1$ are black points of the
columns $x$ and $z$ in a common row. However, one of these columns is black only in row $1$
and the other only in row $h$, a contradiction.

Suppose that $R_2$ is axis-aligned. Then $R_1$ is tilted with 2 adjacent black corners. By
(S3), $p=(x,j)$ and $q=(z,k)$ lie in columns that are black only in one sea row $\sigma$,
and $j,k\ne\sigma$. The other corners of $R_2$ are $(x,k)$ and $(z,j)$, which are white, a
contradiction.

Suppose finally that both are tilted. The side opposite to $pq$ in $R_1$ is black, so (S3)
applies to $R_1$, and $p$ and $q$ lie on one side of the double $z_1$ in the column range
of $R_1$. The diagonal of $R_2$ other than $pq$ is black, so (S2) applies to $R_2$, and the
double $z_2$ in the column range of $R_2$ lies strictly between the columns of $p$ and $q$.
Hence $z_2\ne z_1$, and $z_2$ is a second double in the column range of $R_1$, a
contradiction. Thus (iii) holds, and $Z$ is valid by Lemma~\ref{lem:criterion}.
\end{proof}

\begin{proof}[Proof of Proposition~\ref{thm:general}]
Theorem~\ref{thm:rowbound} gives the upper bound. Take $H$ to be the complete bipartite
graph with parts of sizes $\lfloor h/2\rfloor$ and $\lceil h/2\rceil$, so $q=q_h$, and
place the doubles at $p_j=1+(j-1)(W_h+1)$. The last double is in column
$1+(q_h-1)(W_h+1)=M_h$. Hence Proposition~\ref{prop:seas} gives a valid blackout with
$m+q_h$ points for every $m\ge M_h$.
\end{proof}

The proof uses the spacing $W_h+1$ only to keep 2 doubles out of the column range of one
tilted rectangle.

\section{Odd heights}\label{sec:appendix}

We prove Proposition~\ref{prop:polylog} for odd $h$, which completes the proof of
Theorem~\ref{thm:threshold}.
For odd $h$ the reflection $\rho(x,j)=(x,h+1-j)$ of the rows maps parity edges to parity
edges and obstructions to obstructions. We use the sea rows $1$ and $g_1=h-1$, the sea rows
$1$ and $g_2=h-3$, and their images under $\rho$, and we put $g_3=h-1$ and $g_4=h-3$.

\begin{lemma}[four blocks]\label{lem:families}
Let $h\ge9$ be odd and let $\mathcal F$ be a set of parity edges.
\begin{enumerate}[(a)]
\item There is a partition of $\mathcal F$ into sets $\mathcal E_1,\dots,\mathcal E_4$,
some of which may be empty, such that the edges of $\mathcal E_i$ are good for $g_i$ for
$i\le2$, and the edges of $\rho(\mathcal E_i)$ are good for $g_i$ for $i\ge3$.
\item Put $\mathcal E_i'=\mathcal E_i$ for $i\le2$ and $\mathcal E_i'=\rho(\mathcal E_i)$
for $i\ge3$. Suppose that for each $i$ there are an integer $N_i\ge1$ and columns in
$\{1,\dots,N_i\}$ for the edges of $\mathcal E_i'$ such that no subset of $\mathcal E_i'$
is bad for the sea rows $1$ and $g_i$. Then for every $m\ge N_1+N_2+N_3+N_4+24W_h$ there
is a valid blackout of the $h\times m$ grid with $m+|\mathcal F|$ points.
\end{enumerate}
\end{lemma}

\begin{proof}
(a) Both $g=h-1$ and $g=h-3$ are even and satisfy $2g-1>h$, since $h\ge9$. We show that
for every parity edge $e=\{r,s\}$, with $r$ odd, one of $e$ and $\rho(e)$ is
good for $h-1$ or for $h-3$. For $g=h-1$, Definition~\ref{def:good} only involves $j=1$.
So $e$ is good for $h-1$ unless $r=h$, or $r\ge3$ and $h-r$ is a perfect square, where
$h-r$ is even. Suppose that $h-r=4\mu^2$ with $\mu\ge1$ and that $s\le h-3$. Then $e$ lies
in the rows $1$ to $h-3$, and for $g=h-3$ the numbers $j(g-r+j)$ with $j=1,2,3$ are
\[
 4\mu^2-2,\qquad 2(4\mu^2-1),\qquad 12\mu^2 .
\]
The first 2 are even and not divisible by $4$, and the third is 3 times a square. None is a
perfect square, so $e$ is good for $h-3$. This leaves the edges with $r=h$ and the edges
with $r=h-4\mu^2\ge3$ and $s=h-1$. If $r=h$, then $\rho(e)$ has the odd row $1$ and is good
for $h-1$. In the last case $\rho(e)=\{1+4\mu^2,2\}$, where $1+4\mu^2\le h-2$. If
$h-1-4\mu^2$ is not a perfect square, then $\rho(e)$ is good for $h-1$. Otherwise
$h-(1+4\mu^2)=4\mu'^2$ with $\mu'\ge1$, and $\rho(e)$ is good for $h-3$ by the computation
above.

(b) Let $X_e\in\{1,\dots,N_i\}$ be the column of $e\in\mathcal E_i$ for $i\le2$, and the
column of $\rho(e)$ for $i\ge3$. Define
\[
 s_1=1,\qquad s_{i+1}=s_i+N_i+8W_h,\qquad z=s_3-4W_h ,
\]
and define a blackout $Z$ of the strip as follows.
\begin{itemize}
\item For $e\in\mathcal E_i$, column $x_e=s_i-1+X_e$ is a double on $e$.
\item For $e\in\mathcal E_i$ with $i\le2$ and $a\in A_e$, column $x_e+a$ is a singleton in
row $1$ if $a<0$, and in row $g_i$ if $a>0$.
\item For $e\in\mathcal E_i$ with $i\ge3$ and $a\in A_{\rho(e)}$, column $x_e+a$ is a
singleton in row $h$ if $a<0$, and in row $h+1-g_i$ if $a>0$.
\item Every other column $x$ is a singleton in row $1$ if $x<z$, and in row $h$
if $x\ge z$.
\end{itemize}
Put $U_i=[s_i-2W_h,\,s_i+N_i-1+2W_h]$ and $I_i=[s_i-4W_h,\,s_i+N_i-1+4W_h]$. By
Lemma~\ref{lem:onedouble}(a), the columns in the first 3 items for $\mathcal E_i$ lie in
$U_i$. The intervals $I_1,\dots,I_4$ are disjoint, the intervals $I_1$ and $I_2$ lie to the
left of column $z$, and $I_3$ and $I_4$ start at column $z$ or later. Hence $Z$ is well
defined, and in the columns of $I_i$ it satisfies the hypotheses of Lemma~\ref{lem:block}
for $i\le2$. For $i\ge3$ the reflected blackout $\rho(Z)$ satisfies them.

We show that $Z$ contains no obstruction $Q$. By Lemma~\ref{lem:obswidth}, $Q$ lies in
$2W_h+1$ consecutive columns. If $Q$ has a point in a column of some $U_i$, then $Q$ lies in
the columns of $I_i$, which contradicts Lemma~\ref{lem:block} for $Z$ or for $\rho(Z)$.
Otherwise every point of $Q$ lies in row $1$ and in a column $x<z$, or in row $h$ and in a
column $x\ge z$. These points form a chain, so $Q$ is not a corner triple or a mixed
quadruple by Lemma~\ref{lem:chain}. It is not a rival pair by Lemma~\ref{lem:rival}.

All doubles of $Z$ lie in the columns $1$ to $s_4+N_4-1=N_1+N_2+N_3+N_4+24W_h$. For $m$ at
least this number let $S$ be the set of points of $Z$ in the columns $1$ to $m$. Every
column of $S$ is a singleton or a double, and the row pairs of the doubles are the edges of
$\mathcal F$, so $|S|=m+|\mathcal F|$, and $S$ is valid by Lemma~\ref{lem:reduction}.
\end{proof}

\begin{proof}[Proof of Proposition~\ref{prop:polylog} for odd $h$]
Let $\mathcal F$ be the set of all parity edges, with the partition of
Lemma~\ref{lem:families}(a). Fix $i$, and write $g=g_i$. The edges of $\mathcal E_i'$ are
good for $g$. We place the normal ones by classes as in the proof for even $h$, in
intervals of the lengths $\lceil c_2(\omega^2\nu_\omega+h^2\lambda_h^3)\rceil$, where now
$\nu_\omega$ is the number of normal edges of $\mathcal E_i'$ in the class
$\mathcal C_\omega$. If some edges of
$\mathcal E_i'$ are not normal, there are at most $7h$ of them, and Lemma~\ref{lem:placement}
places them in one more interval of length $\lceil7c_0h\,\tmax(h)^2\rceil$. We put $8W_h$
columns between consecutive intervals, so by Lemma~\ref{lem:separation} no subset of
$\mathcal E_i'$ is bad. Let $N_i$ be the last column of the last interval, or $N_i=1$ if
$\mathcal E_i$ is empty. The weights for the sea rows $1$ and $g$ are defined for all
parity edges, Lemma~\ref{lem:moments} bounds their second moment for every $g$, and
$u(e)\le2^{12}h$ bounds the number of classes as before, so the estimate in the proof for even $h$ gives
\[
 N_i\le c_4\,h^2\lambda_h^{15}+7c_0h\,\tmax(h)^2+1+2h^2 .
\]
By~\cite[Theorem~315]{hardywright2008} there is an absolute constant $K$ with
$\tau(k)\le Kk^{1/4}$, so $\tmax(h)^2\le K^2h$. With $24W_h\le6h^2$ and $\lambda_h\ge1$ we
get
\[
 N_1+N_2+N_3+N_4+24W_h\le(4c_4+28c_0K^2+18)\,h^2\lambda_h^{15}.
\]
Now Lemma~\ref{lem:families}(b) gives the claim with $c_3=4c_4+28c_0K^2+18$, which also
satisfies $c_3\ge c_4$ for even $h$.
\end{proof}

\section{Computer checks}\label{sec:verify}

The bounds $w(h)\le h$ of Proposition~\ref{prop:wvalues} are $9$ unsatisfiable SAT
instances. For each instance CaDiCaL~\cite{biere2024} produced an LRAT proof, which was
accepted by 2 checkers, the program \texttt{lrat-check} of
drat-trim~\cite{cruzfilipe2017,wetzler2014} and the LRAT checker of the Lean core library.
A Python program and a program compiled from a Lean definition of the formula write
identical files, and Section~S1 of the supplement describes them and the record of the
certificates. The values of $f(h,m)$ for $h\le6$ and on the $7\times7$ and $7\times8$
grids in Section~S2 of the supplement rest on explicit blackouts, which were
checked from Definition~\ref{def:valid} by at least 2 separately written programs, and on
$739$ further instances with certificates checked in the same way, of which $256$ are for
the $7\times7$ and $7\times8$ grids, and Sections~S2, S4 and~S5 of the supplement describe
them. The repository~\cite{repo} holds the scripts and
the records, and a Lean development in it proves, among other results, the row bound, both
directions of Proposition~\ref{thm:equality}, and Theorem~\ref{thm:window} in terms of an upper
bound on the width of windows (Section~S7 of the supplement).

\bibliographystyle{plain}
\bibliography{extremal}

\end{document}